\documentclass[11pt]{amsart}
\usepackage{amsmath,amssymb,mathtools}
\usepackage[margin=1.15in]{geometry}
\usepackage{tikz,booktabs}
\usetikzlibrary{arrows.meta,positioning}
\usepackage[hidelinks]{hyperref}
\hypersetup{pdftitle={Trace-class energy defect operators and spectral localization for Oseen evolutions},pdfsubject={Research draft; conditional construction applications},pdfkeywords={Oseen, energy defect, trace class, spectral measure, nonuniqueness}}
\numberwithin{equation}{section}
\newtheorem{theorem}{Theorem}[section]
\newtheorem{lemma}[theorem]{Lemma}
\newtheorem{proposition}[theorem]{Proposition}
\newtheorem{corollary}[theorem]{Corollary}
\theoremstyle{definition}

\newtheorem{hypothesis}[theorem]{Construction hypothesis}
\theoremstyle{remark}

\newcommand{\R}{\mathbb R}
\newcommand{\T}{\mathbb T}
\newcommand{\Pp}{\mathbb P}
\newcommand{\N}{\mathcal N}
\newcommand{\Lop}{\mathcal L}
\newcommand{\B}{\mathcal B}
\newcommand{\norm}[1]{\lVert #1\rVert}
\newcommand{\eps}{\varepsilon}
\title[Energy defect operators for Oseen evolutions]{Trace-class energy defect operators and spectral localization for Oseen evolutions}
 \author{Francisco Javier Fern\'andez Fern\'andez}
\address{Universidade de Santiago de Compostela}
\email{fjavier.fernandez@usc.es}
\date{\today}
\begin{document}
\begin{abstract}
For a divergence-free energy-class drift that is essentially bounded on each time strip separated from the initial endpoint, we identify the space of homogeneous Oseen solutions with zero weak initial trace as a Hilbert space. Evaluation at a positive time is Hilbert--Schmidt, including on the whole space, and injective. For the evolution with reflected drift, the loss of norm at its weak terminal trace is represented by a positive trace-class operator and admits an exact representation by a spatial projection-valued measure on the defect space. Under an explicitly stated construction hypothesis supplied by a companion manuscript, we obtain nonunique solutions with a common strong initial datum, the energy inequality from zero and every starting time other than the joining time, and, for two branches, the distributional local energy equality. A common smooth initial datum can be imposed on drift and transported field so that both leave every critical Prodi--Serrin class at the same terminal time. Smooth approximations of the same drift at fixed viscosity select an injective H\"older continuous curve of distinct limits. Separated and moving-center cascades yield defect spaces of infinite dimension for other drifts, including infinite multiplicity at a single site. An abstract cost formula distinguishes defect measures from those realizable by incoming data. We also obtain an exact temporal integrability threshold for the force realizing the chosen drift as a Navier--Stokes trajectory. The abstract results are independent of the construction; the applications that use it remain conditional on its validity. The representation applies to possible energy jumps of an unforced Navier--Stokes solution, but does not establish that such jumps occur or that they are excluded.
\end{abstract}
\maketitle

\section{Setting and scope}
Let $\Omega=\R^3$ or the flat cubic torus $(\R/2\pi\mathbb Z)^3$, with Lebesgue measure. Put $H=L^2_\sigma(\Omega)$, $X=H^1(\Omega)^3\cap H$, and fix $\nu>0$ and $R>0$. All Hilbert spaces are real. Let $\Pp$ be the orthogonal Helmholtz projection, and write
\[
 \B(b,z)=\Pp\operatorname{div}(z\otimes b),\qquad
 \Lop_b z=\partial_r z-\nu\Delta z+\B(b,z).
\]
Here $(z\otimes b)_{ij}=z_i b_j$. We assume throughout the abstract part that
\begin{equation}\label{hyp:b}
 b\in L^\infty(0,R;H)\cap L^2(0,R;X),\qquad
 b\in L^\infty((\eps,R)\times\Omega)\quad(0<\eps<R).
\end{equation}
Solutions are understood in the solenoidal distributional formulation, with the initial term specified by their weak trace. Explicitly, on $[0,R]$ a solution with weak trace $h$ and force $G$ satisfies
\[
 -\int_0^R(z,\partial_r\phi)+\nu\int_0^R(\nabla z,\nabla\phi)
 -\int_0^R\!\int_\Omega(z\otimes b):\nabla\phi
 =(h,\phi(0))+\int_0^R\langle G,\phi\rangle
\]
for smooth solenoidal tests vanishing near $R$, compactly supported in space on $\R^3$ or periodic on the torus. The homogeneous case has $G=0$. No energy inequality at a singular endpoint is part of this definition. On a closed interval of positive times the usual variational theory applies; see \cite[Ch.~III, Sec.~4.4, Theorem~4.1 and Remark~4.3]{LM}. Indeed the transport form is bounded on $X$, its diagonal vanishes, and adding the $H$ inner product gives coercivity. The Hilbert-triple chain rule supplies strong continuity and the energy identity on such intervals. We denote the resulting contraction propagator by $E(t,s)$ for $0<s\le t\le R$.

Our starting point is a distinction between the energy of a weak trace and the limiting energy of an evolution. The scalar local-energy and regularization counterexamples of Moerschell and Sorella \cite[Theorems 1.1--1.2]{MS} provide important precedents, but their drifts cannot also be in the periodic scalar uniqueness class $L^2_tL^2_x$ of Bonicatto, Ciampa and Crippa \cite[Theorem 2.7]{BCC}. A planar scalar example can be lifted to a three-dimensional vector solution with pressure zero by taking $b=(b_1,b_2,0)$ and $u=(0,0,\rho)$, independent of the third coordinate. It does not yield the energy-class drifts used below. The role of pressure in passive solenoidal vector mixing is studied in \cite{KW}. The scalar inverse cascade of Cheskidov and Liu \cite{CL} is a methodological antecedent identified in the companion work. For a different use of Oseen duality with critical drift hypotheses see Cheskidov and Luo \cite[Appendix A]{CLuo}; the cascade used here does not meet their critical mixed-norm condition. For the periodic duality problem with prescribed drift in $L^2_tL^\infty_x$, see also \cite[Sec.~5.3]{Li}; this drift hypothesis is not met here. Energy measures at a first possible singular time of Navier--Stokes are studied in \cite{LS}; our aim here is a representation through the space of homogeneous Oseen solutions with zero weak trace. Huang \cite[Theorem~2.3(b)]{HHA} constructs a zero-weak-trace adjoint associated with an endpoint energy atom of a smooth preterminal periodic Navier--Stokes flow. The pressure-work mechanism for endpoint atoms is also studied in \cite{HHB}. In contrast, the representation below applies to all incoming data for a prescribed drift, without an atomicity hypothesis. The algebra of the defect of a contraction is classical; our aim is the PDE identification of its factor and its spatial and Schatten-class properties. We make no claim of absolute bibliographic priority.

Sections \ref{sec:abstract}--\ref{sec:measures}, the realization-cost theory in Subsection~\ref{sec:cost}, and the conditional Navier--Stokes identity in Section \ref{sec:NS} use only the abstract drift hypotheses (and the stated Navier--Stokes assumptions for the latter application). The applications in Sections \ref{sec:example}--\ref{sec:force}, apart from the abstract classification of continuations and the realization-cost theory, additionally assume the explicit cascade properties recorded in Hypothesis \ref{hyp:cascade}, from the companion research manuscript \cite{companion}. The latter is not an independently reviewed publication; we separate its role from the proofs given here.

\section{The Hilbert space of defects}\label{sec:abstract}
Define
\[
 \N_b=\{z\in C_w([0,R];H)\cap L^2(0,R;X):
             \Lop_bz=0,\ z(0)=0\}.
\]
The notation $C_w$ refers to weak continuity in $H$. For $z\in\N_b$, the energy equality on positive intervals yields
\begin{equation}\label{eq:m}
 m(z)^2:=\lim_{r\downarrow0}\norm{z(r)}_H^2
 =\norm{z(t)}_H^2+2\nu\int_0^t\norm{\nabla z} _2^2\,dr
 \quad(0<t\le R).
\end{equation}
The limit is finite because a weakly continuous map on a compact interval is bounded. Polarization yields, for $z,w\in\N_b$,
\begin{equation}\label{eq:inner}
 (z,w)_{\N_b}:=(z(R),w(R))_H+2\nu\int_0^R(\nabla z,\nabla w)\,dr
 =\lim_{r\downarrow0}(z(r),w(r))_H.
\end{equation}
\begin{theorem}\label{thm:hilbert}
The space $\N_b$ with \eqref{eq:inner} is a Hilbert space, and its norm is $m$. Every evaluation $J_t:\N_b\to H$, $J_tz=z(t)$, $0<t\le R$, is a contraction.
\end{theorem}
\begin{proof}
The expression in \eqref{eq:inner} is bilinear and symmetric. If $m(z)=0$, \eqref{eq:m} gives $z(t)=0$ for every $t>0$. For a Cauchy sequence in $m$, \eqref{eq:m} gives uniform convergence in the $H$ norm of the differences on $[0,R]$ (at zero all values vanish), and convergence in $L^2(0,R;X)$, since the time integral of the squared $H$ norm is bounded by $R m^2$. The pointwise limit is weakly continuous, by uniform convergence of scalar pairings, and its trace is zero. Against smooth solenoidal tests the transport term converges by $b\in L^2_tL^2_x$ and strong convergence in $L^2_tH$. Thus the limit belongs to $\N_b$. The terminal value and gradients converge in the defining inner product, hence convergence holds in $m$. The contraction assertion follows from \eqref{eq:m}.
\end{proof}

\begin{lemma}[Strong-trace problem]\label{lem:strong}
For $h\in H$ and $G\in L^2(0,R;X^*)$, there is a unique solution $k\in C([0,R];H)\cap L^2(0,R;X)$ of $\Lop_b k=G$ with $k(0)=h$. It satisfies
\[
 \tfrac12\norm{k(t)}_H^2+\nu\int_0^t\norm{\nabla k} _2^2
 =\tfrac12\norm h_H^2+\int_0^t\langle G,k\rangle.
\]
\end{lemma}
\begin{proof}
Solve on $[\eps,R]$ with datum $h$ at $\eps$. The bounded form on this interval gives the solution and chain rule. Young's inequality applied to $\langle G,k_\eps\rangle$, followed by Gronwall, gives, with a constant independent of $\eps$,
\[
 \norm{k_\eps(t)}_H^2+\nu\int_\eps^t\norm{\nabla k_\eps} _2^2
 \le e^{C(t-\eps)}\left(\norm h_H^2+C\int_\eps^t\norm G_{X^*}^2\right).
\]
Extend by zero for compactness only. Extract weak limits in $L^2X$ and weak-star limits in $L^\infty H$. In the weak equation the initial pairing $(h,\phi(\eps))$ tends to $(h,\phi(0))$, and the linear transport passes to the limit because $b\cdot\nabla\phi\in L^2_{t,x}$. The diffusion and force pass by weak convergence and integrability. Pairings against smooth solenoidal spatial tests have integrable distributional time derivatives and hence a continuous extension to zero with value $(h,\phi)$. Density and the uniform bound give the weak trace. On positive intervals the equation yields the chain rule and strong continuity. Weak-star lower semicontinuity of the $L^\infty(0,t;H)$ norm and the displayed estimate give $\limsup_{r\downarrow0}\norm{k(r)}_H\le\norm h_H$. The weak trace is therefore strong. Integrate the local energy identity from $s>0$ and let $s\downarrow0$; all terms are integrable. The difference of two such solutions is contractive on positive intervals and has strong zero trace, so it vanishes.
\end{proof}

If $b$ also belongs to $L^{2,\infty}_tL^\infty_x$, the low-frequency rigidity argument of Cheskidov and Liu \cite[Proposition 11]{CL}, adapted to the projected system in the companion \cite{companion}, gives $\N_b=\{0\}$. Indeed the positive-strip boundedness in \eqref{hyp:b} ensures the energy equality on each such interval for every defect. Consequently the defect operator defined in the next section vanishes. This use of the weak endpoint does not assert uniqueness for unrestricted distributional solutions with an arbitrary weak-$L^2$ drift.

\section{Representation of terminal energy loss}\label{sec:representation}
Given $g\in H$, let $W_g$ be the forward evolution with drift $-b(R-t)$ and $W_g(0)=g$ for $0\le t<R$. Variational solutions on compact subintervals are compatible, with
\begin{equation}\label{eq:Wenergy}
 \norm{W_g(t)}_H^2+2\nu\int_0^t\norm{\nabla W_g}_2^2\,ds=\norm g_H^2.
\end{equation}
For each smooth spatial solenoidal test, the time derivative of its pairing with $W_g$ is bounded by a constant times $\norm{\nabla W_g}_2+\norm{b(R-t)}_2\norm{W_g}_2$. This is integrable. Density gives a weak limit $h_g$ at $R$. Write $V(r)=W_g(R-r)$ and $V(0)=h_g$. Define
\[
 D_b(g)=\lim_{r\downarrow0}\norm{V(r)}_H^2-\norm{h_g}_H^2\ge0.
\]
\begin{theorem}[Representation and energy decomposition]\label{thm:representation}
There is a unique $Z_g\in\N_b$ such that $V(r)-h_g-Z_g(r)\to0$ strongly in $H$ as $r\downarrow0$. It satisfies
\begin{equation}\label{eq:max}
\begin{aligned}
 Z_g&=J_R^*g,\qquad Q_b:=J_RJ_R^*,\\
 D_b(g)&=m(Z_g)^2=(Q_bg,g)_H\\
 &=\max_{m(z)\le1}|(g,J_Rz)_H|^2.
\end{aligned}
\end{equation}
Here the maximum ranges over $z\in\N_b$. With $S_bg=h_g$ and $G_bg=\nabla W_g$ as an element of $L^2((0,R)\times\Omega)^{3\times3}$,
\begin{equation}\label{eq:decomp}
 I=S_b^*S_b+2\nu G_b^*G_b+Q_b,
 \qquad 0\le Q_b\le I.
\end{equation}
\end{theorem}
\begin{proof}
Time reversal gives $\partial_r V=-\nu\Delta V-\B(b,V)$ and $\Lop_b V=-2\nu\Delta V\in L^2X^*$. Solve this forced problem with strong initial value $h_g$ by Lemma \ref{lem:strong}; call its solution $k$. Then $Z_g=V-k\in\N_b$. The weak trace of $Z_g$ and strong trace of $k$ give $m(Z_g)^2=D_b(g)$. If another such element existed, their difference would have strong zero trace and contractivity would force it to be zero.

For $z\in\N_b$ the product rule on positive intervals gives
\[
 \frac{d}{dr}(V,z)_H
 =\nu(\nabla V,\nabla z)-\nu(\nabla z,\nabla V)
 -(b\cdot\nabla V,z)-(b\cdot\nabla z,V)=0.
\]
The transport cancellation is valid by density and the boundedness of $b$ on these intervals. Letting $r\downarrow0$ and using \eqref{eq:inner},
\[
 (g,J_Rz)_H=\lim_{r\downarrow0}(V(r),z(r))_H=(Z_g,z)_{\N_b}.
\]
Thus $Z_g=J_R^*g$ by the Riesz theorem. Cauchy--Schwarz gives \eqref{eq:max}, with equality for $Z_g/m(Z_g)$ when $m(Z_g)>0$, and $z=0$ otherwise. Both $S_b$ and $G_b$ are linear and bounded by \eqref{eq:Wenergy}. Letting $t\uparrow R$ there gives the quadratic form identity \eqref{eq:decomp}; real polarization yields the operator equality.
\end{proof}
\begin{figure}[htbp]
\centering
\begin{tikzpicture}[font=\normalfont\normalsize,>=Stealth,box/.style={draw,rounded corners=2pt,align=center,inner sep=6pt}]
\node[box] (g) at (0,0) {$g\in H$\\$\norm g_H^2$};
\node[box] (s) at (-4,-2.0) {$S_bg$\\Weak terminal trace};
\node[box] (d) at (0,-2.0) {$\sqrt{2\nu}\,G_bg$\\Viscous dissipation};
\node[box] (q) at (4,-2.0) {$J_R^*g$\\Concentration defect};
\draw[->] (g.south) -- (s.north);
\draw[->] (g.south) -- (d.north);
\draw[->] (g.south) -- (q.north);
\node at (0,-3.15) {$\norm g_H^2=\norm{S_bg}_H^2+2\nu\norm{G_bg}_2^2+m(J_R^*g)^2$};
\end{tikzpicture}
\caption{The norm decomposition for the reflected evolution. The three outputs lie in different Hilbert spaces; the diagram does not assert an orthogonal decomposition inside $H$.}
\end{figure}

\section{Compactness and spectral structure}\label{sec:compact}
\begin{theorem}\label{thm:compact}
For every $0<t\le R$, $J_t$ is compact and injective, on either domain. Consequently $Q_b$ is compact, positive and self-adjoint, and $\norm{Q_b}<1$. Moreover,
\begin{align*}
 \ker Q_b&=\ker J_R^*=(\operatorname{Ran}J_R)^\perp,\\
 Q_b=0&\quad\Longleftrightarrow\quad\N_b=\{0\}
 \quad\Longleftrightarrow\quad D_b(g)=0\text{ for all }g\in H.
\end{align*}
If $Q_b\ne0$, its largest eigenvalue lies in $(0,1)$ and is the maximum of $D_b(g)$ over $\norm g_H=1$.
\end{theorem}
\begin{proof}[Proof of compactness]
Write $H_\tau=e^{\nu\tau\Delta}$, and $K_\tau=H_\tau\Pp\operatorname{div}$ acting on tensor fields. Its convolution kernel, also denoted by $K_\tau$, belongs to $L^2$ for every $\tau>0$: this follows from Plancherel since the Fourier symbol is bounded by $C|\xi|e^{-\nu\tau|\xi|^2}$. The same statement holds on the torus by summation of its Fourier coefficients. The kernel depends continuously on $\tau$ in $L^2$ on compact positive intervals; spatial translations are continuous in $L^2$. Also $\norm{K_\tau}_{L^2\to L^2}\le C_\nu\tau^{-1/2}$.

On positive intervals the heat variation-of-constants formula holds for the projected equation by the Fourier heat equation with source $-\Pp\operatorname{div}(z\otimes b)$ (or by testing against the backward heat evolution). For $z\in\N_b$ and $t>0$, it gives
\begin{equation}\label{eq:mild}
 z(t)=-\int_0^t K_{t-s}(z(s)\otimes b(s))\,ds .
\end{equation}
Indeed, the initial heat term from $\eps>0$ tends weakly to zero as $\eps\downarrow0$, by the weak trace and strong continuity of the heat semigroup on each fixed test. The integral converges strongly: for $s\le t-\delta$ use the $L^1\to L^2$ bound furnished by the kernel norm and $\norm{z\otimes b}_1\le m(z)\norm b_2$; near $t$ use $\norm{z\otimes b}_2\le m(z)\norm b_\infty$ and the integrable $\tau^{-1/2}$ bound. Thus \eqref{eq:mild} holds in $H$.

Consider $m(z)\le1$. The last interval $(t-\delta,t)$ contributes at most $C\sqrt\delta\norm b_{L^\infty((t/2,t)\times\Omega)}$ if $\delta<t/2$. In the earlier integral on $\R^3$ replace $b$ by $\mathbf1_{B_L} b$. The norm of the error is bounded by
\[
 C_{\nu,\delta}\int_0^{t-\delta}\norm{\mathbf1_{\Omega\setminus B_L} b(s)}_2\,ds\longrightarrow0
\]
uniformly over the unit ball. On the torus no truncation is needed. With this truncation, the kernel functions $K_{t-s}(\cdot-y)$, for $s\in[0,t-\delta]$, $y$ in the closed ball (or torus), form a compact subset of $L^2$, component by component. Approximate them uniformly by a finite collection of kernels, choosing a measurable nearest index (ties broken by index order). Integrating the coefficients against $z_i b_j$ produces a finite-dimensional approximation to the earlier integral, with error at most the uniform kernel error times $C\int_0^t\norm b_2$. Thus the earlier image is totally bounded. First making the late interval small, then the spatial tail and kernel errors small, proves that $J_t$ is compact. This proof does not assume compactness of the heat semigroup on $\R^3$.
\end{proof}
\begin{proof}[Proof of injectivity]
Fix $0<s<t$ with $z(s)\in X$. Write $A=-\Delta$ on $H$, $F=-\Pp(b\cdot\nabla z)$. On $[s,t]$, $F\in L^2H$ and $\norm F_H\le M\norm{\nabla z}_2$, $M=\norm b_{L^\infty((s,t)\times\Omega)}$. The heat equation $z'+\nu Az=F$ has $Az,z'\in L^2H$: for the initial term integrate $|\xi|^4e^{-2\nu|\xi|^2(r-s)}$ in time and use $z(s)\in X$; for the forcing use the $L^1$ norm of the scalar time kernel $|\xi|^2e^{-\nu|\xi|^2\tau}$ and Plancherel. The zero Fourier mode on the torus has $A=0$. The Hilbert-triple identity, or Fourier cutoffs, then gives continuity in $X$ and the chain rule for $\norm{A^{1/2}z}^2$.

Where $z\ne0$ define $N=(Az,z)/\norm z^2$, interpreted as $\norm{\nabla z}^2/\norm z^2$. It is locally absolutely continuous and, almost everywhere,
\begin{align*}
 N'&=\frac{-2\nu\norm{(A-N)z}^2+2((A-N)z,F)}{\norm z^2}\\
 &\le\frac{\norm F^2}{2\nu\norm z^2}\le\frac{M^2}{2\nu}N.
\end{align*}
Thus $N$ remains bounded up to any first vanishing time. The exact energy identity gives $(\log\norm z^2)'=-2\nu N$ while the norm is nonzero. Its integral prevents a first zero at finite positive time. If $z(t)=0$ and $z$ is not identically zero before $t$, one can choose such an $s<t$ with $z(s)\in X$ and nonzero norm by positive-time continuity and $L^2X$ regularity, a contradiction. Forward uniqueness then gives $z=0$ on the whole interval. This argument proves backward injectivity without using a theorem at the singular endpoint.
\end{proof}
\begin{proof}[Proof of the spectral assertions]
The operator $Q_b=J_RJ_R^*$ is compact and positive by the first part. If $\norm{J_R}=1$, compactness would give a unit $z\in\N_b$ with $\norm{z(R)}=1$; \eqref{eq:m} then implies $\nabla z=0$ almost everywhere. On $\R^3$ this forces $z=0$; on the torus it makes $z$ spatially constant, and the equation and zero weak trace imply zero. This contradicts $m(z)=1$. (The case $\N_b=\{0\}$ is immediate.) The kernel statement follows by taking the quadratic form of $Q_b$. If $Q_b=0$, then $J_R^*=0$, hence $J_R=0$; injectivity gives $\N_b=\{0\}$. The remaining equivalences follow from Theorem \ref{thm:representation}; zero defect for a given $g$ is equivalent to strong terminal continuity of $W_g$ by its weak trace. The compact self-adjoint spectral theorem gives the maximum and a unit eigenvector for it.
\end{proof}
\begin{corollary}[Dependence on the horizon]\label{cor:horizon}
Restriction identifies the defect spaces for all $0<t\le R$ isometrically; extension is by $E(R,t)$ on positive intervals. With this identification, $J_t^*J_t\to I_{\N_b}$ strongly as $t\downarrow0$, and
\[
 J_s^*J_s\ge J_t^*J_t\quad(0<s<t),\qquad
 J_tJ_t^*=E(t,s)J_sJ_s^*E(t,s)^*.
\]
If $\N_b\ne\{0\}$, then $\norm{J_tJ_t^*}\to1$ as $t\downarrow0$; for each fixed $j\le\dim\N_b$, the $j$th positive eigenvalue tends to one.
\end{corollary}
\begin{proof}
Extension preserves the weak trace and its limiting norm. Identity \eqref{eq:m} gives the monotone quadratic forms and their pointwise convergence to $m^2$. Since $0\le I-J_t^*J_t\le I$, this gives strong convergence. On any fixed finite-dimensional subspace convergence is uniform on the unit sphere; the min--max principle gives the eigenvalue assertion. The nonzero spectra of $J_t^*J_t$ and $J_tJ_t^*$ coincide. The propagator identity follows from $J_t=E(t,s)J_s$. This does not assert norm convergence to the identity when the defect space is infinite-dimensional.
\end{proof}

\subsection{Schatten-class refinement}
Write $Q_t=J_tJ_t^*$ and $A_t=J_t^*J_t$, identifying all shorter defect spaces by Corollary~\ref{cor:horizon}.
\begin{theorem}\label{thm:trace}
For every $0<t\le R$, $J_t$ is Hilbert--Schmidt and $Q_t$ is trace class. On positive times $Q_t$ is continuous in trace norm, and
\begin{equation}\label{eq:trace-evolution}
 \operatorname{Tr}Q_s-\operatorname{Tr}Q_t
 =2\nu\int_s^t\|\nabla J_r\|_{\mathfrak S_2}^2\,dr\quad(0<s<t\le R).
\end{equation}
The trace tends to $\dim\N_b$ as $t\downarrow0$, with infinity allowed. The gradient in this formula is the evaluation of the spatial gradient, defined on positive times.
\end{theorem}
\begin{proof}
Let $L_\tau$ denote the convolution kernel of $H_\tau\Pp$, acting on vectors. Its matrix norm in $L^2$ is bounded by $C_\nu(1+\tau^{-3/4})$ for $0<\tau\le R$: the square of the norm is controlled by the Gaussian integral in Fourier space, or its lattice sum (including the bounded zero mode). Since $b$ is solenoidal, the Duhamel integral \eqref{eq:mild} equals $-\int_0^t L_{t-r}*(b\cdot\nabla z)(r)\,dr$ by integration by parts on positive intervals. The estimates below give strong convergence at both ends of this integral, so the two representations agree.

For $r\in(0,t/2)$ the kernel from space-time gradient tensors to vectors is $L_{t-r,ki}(x-y)b_j(r,y)$. Its squared $L^2$ norm over $(r,y,x)$ is bounded by $C_\nu^2(1+(t/2)^{-3/4})^2\int_0^{t/2}\|b(r)\|_2^2\,dr$. The operator is Hilbert--Schmidt, and composing with $z\mapsto\nabla z$, of norm at most $(2\nu)^{-1/2}$ by \eqref{eq:m}, preserves this property.

On $[t/2,t]$ there is a uniform bound $\|\nabla J_r\|\le C_t$. Indeed, for each $z$ choose $s_0\in(t/4,t/2)$ with $\|\nabla z(s_0)\|^2\le 2m(z)^2/(\nu t)$ by averaging. The positive-time heat regularity used in the injectivity proof and testing with $-\Delta z$ give $(\|\nabla z\|^2)'\le M_t^2\|\nabla z\|^2/\nu$, where $M_t$ is the essential bound of $b$ on $(t/4,t)\times\Omega$. Hence one can take $C_t=(2/(\nu t))^{1/2}\exp(M_t^2t/(2\nu))$. The spatial kernel $L_{t-r,ki}(x-y)b_j(r,y)$ has Hilbert--Schmidt norm bounded by $C_\nu(1+(t-r)^{-3/4})\|b(r)\|_2$. For any finite orthonormal family in $\N_b$, apply Minkowski in the direct sum of the corresponding output spaces to the integral on $[t/2,t]$. The sum-of-squares norm of its outputs is bounded by
\[
 C_t C_\nu\|b\|_{L^\infty_tH}\int_{t/2}^t(1+(t-r)^{-3/4})\,dr .
\]
All vector integrals here are strongly measurable by the positive-time regularity and the Bochner measurability of $b$. Taking the supremum over finite families proves the Hilbert--Schmidt assertion, with the sum of the two bounds as an explicit estimate. The gradient bound is an operator-norm bound, not a Hilbert--Schmidt bound at this step.

The defect space is separable, since its norm embeds it isometrically by \eqref{eq:inner} into a separable product of Hilbert spaces. Sum the positive-time energy identities over an orthonormal basis of $\N_b$. Tonelli gives \eqref{eq:trace-evolution}, with the squared Hilbert--Schmidt gradient norm finite almost everywhere on every interval separated from zero. This also proves absolute continuity of the trace there and its derivative formula. More generally the integrated operator identity is $A_s-A_t=2\nu\int_s^t(\nabla J_r)^*\nabla J_r\,dr$, with the integral in trace class: finite basis truncations converge in the integrable trace norm by the squared gradient sum, or one may define the integral first as a positive quadratic form and use Tonelli. The gradient operator family is strongly measurable in Hilbert--Schmidt norm almost everywhere by finite-column approximation. For trace-norm continuity of $Q_t$, fix $s<t$ and use $J_r=E(r,s)J_s$ for $r$ near $t$; strong continuity and contraction of $E(r,s)$ give continuity in Hilbert--Schmidt norm by summing the squared column differences, dominated by $4\|J_s e_j\|^2$. Products then converge in trace norm by the Schatten product inequality. Finally $\|J_t e_j\|^2\uparrow1$ as $t\downarrow0$ for every unit basis vector, so monotone convergence gives the claimed dimension limit.
\end{proof}

\section{Local measures of defect}\label{sec:measures}
For any homogeneous energy-class solution with drift satisfying \eqref{hyp:b}, $z,b\in L^{10/3}_{r,x}\cap L^3_{r,x}$ by Sobolev interpolation and $L^2_{r,x}$ integrability. Define the pressure by $p_z=\sum_{ij}R_iR_j(b_jz_i)$, with the zero Fourier mode omitted on the torus. The standard Riesz multiplier estimates (see \cite[Props.~4.15--4.16]{RP} on $\R^3$ and periodic localization) yield $p_z\in L^{5/3}\cap L^{3/2}$, so the flux $b|z|^2/2+p_z z$ belongs to $L^{10/9}\cap L^1$ in space-time. In particular these statements hold on the whole space, without finite-volume inclusions. The projected formulation recovers the full equation: $\Pp$ extends to $H^{-1}$ and the complementary Fourier projection of $\operatorname{div}(z\otimes b)$ is $-\nabla p_z$. On positive intervals $b$ is bounded and $p_z\in L^2$, so the full time derivative belongs to $L^2H^{-1}$ there. Testing against $\phi z$ for smooth spatial $\phi$, using the full Hilbert-triple product rule and $\operatorname{div}z=\operatorname{div}b=0$, gives
\begin{equation}\label{eq:local}
 \partial_r (|z|^2/2)-\nu\Delta(|z|^2/2)+\nu|\nabla z|^2
 +\operatorname{div}(b|z|^2/2+p_z z)=0
\end{equation}
on positive times. Spatial density justifies the cancellation, and time-dependent tests follow by the same product rule. No smoothness beyond \eqref{hyp:b} is needed here.

\begin{theorem}[Localized defect operators]\label{thm:measure}
For each $z\in\N_b$ there is a finite positive Radon measure $\mu_z$ such that $|z(r)|^2\,dx\to\mu_z$ as $r\downarrow0$ against bounded continuous functions, and $\mu_z(\Omega)=m(z)^2$. There is a positive operator-valued measure $M_b$ on the Borel sets of $\Omega$, with values in bounded operators on $\N_b$, countably additive in the weak operator topology, such that
\[
 (M_b(B)z,z)_{\N_b}=\mu_z(B),\qquad M_b(\Omega)=I_{\N_b}.
\]
In particular $Q_b(B):=J_R M_b(B)J_R^*$ is a positive compact operator-valued measure, with total $Q_b$. The terminal energy measure of $W_g$ is
\begin{equation}\label{eq:terminalmeasure}
 |W_g(t)|^2\,dx\longrightarrow |h_g|^2\,dx+\mu_{Z_g},
 \qquad \mu_{Z_g}(B)=(Q_b(B)g,g)_H.
\end{equation}
If $b$ stays bounded on a space-time neighbourhood of a spatial point near zero, the measures $\mu_z$ vanish on a smaller neighbourhood of that point. In particular, if the support of $b(r)$ is contained in shrinking neighbourhoods of a compact set $K$ as $r\downarrow0$, all $\mu_z$ are supported in $K$.
\end{theorem}
\begin{proof}
For each compactly supported smooth $\phi$, \eqref{eq:local} shows that the derivative of $\int\phi |z|^2$ is integrable down to zero. The limit defines a positive bounded functional on $C_0(\Omega)$ by the uniform $H$ bound and density, hence a finite Radon measure. On the torus its mass is $m(z)^2$. On $\R^3$ use a smooth cutoff $\chi_L$ equal to one outside $B_{2L}$, zero on $B_L$, with $\norm{\nabla\chi_L}_\infty=O(L^{-1})$ and $\norm{\Delta\chi_L}_\infty=O(L^{-2})$. Integrating \eqref{eq:local} between $0<r<s$ with $s$ fixed gives an upper bound for $\int\chi_L |z(r)|^2$ by its value at $s$ plus
\[
 2\nu\int_0^s\!\int_{|x|>L}|\nabla z|^2
 +C_\nu L^{-2}\int_0^s\norm z_2^2
 +CL^{-1}\int_0^s\norm{b|z|^2/2+p_z z}_1.
\]
Use compact cutoffs tending to one to justify this noncompact test, since all the volume terms are integrable. The bound tends to zero as $L\to\infty$, uniformly in $0<r<s$. This is tightness; together with the total norm limit it yields the mass assertion and convergence against bounded continuous functions.

Polarization of the measures gives signed measures $\mu_{z,w}=(\mu_{z+w}-\mu_{z-w})/4$. For each Borel set the resulting form is bilinear and positive (the identities for quadratic measures hold on continuous tests and therefore on all Borel sets). Cauchy--Schwarz for positive forms gives $|\mu_{z,w}(B)|\le m(z)m(w)$, because $0\le\mu_z(B)\le m(z)^2$. Riesz representation yields $M_b(B)$, with $0\le M_b(B)\le I$. Countable additivity follows from the polarized scalar measures; the total is \eqref{eq:inner}. Compactness of $Q_b(B)$ follows from the compactness of $J_R$. The decomposition $V=k+Z_g$ in Theorem \ref{thm:representation}, the strong trace of $k$, and the weak zero trace of $Z_g$ show that the cross terms against any bounded continuous test vanish, proving \eqref{eq:terminalmeasure}.

For locality, take $\chi$ smooth compactly supported in a region where $b$ remains bounded as $r\downarrow0$, and $\eta$ smooth with $\eta=1$ near $\operatorname{supp}\chi$, supported in the same region. Split $b_jz_i$ into $\eta b_jz_i$ and $(1-\eta)b_jz_i$. In the near part use
\[
 \partial_l p_{\mathrm{near}}=\sum_i R_lR_i\sum_j\partial_j(\eta b_jz_i),
 \qquad \sum_j\partial_j(\eta b_jz_i)=\eta b\cdot\nabla z_i+(b\cdot\nabla\eta)z_i.
\]
This is in $L^2_{r,x}$ on a sufficiently short interval. In the far part use the separated third derivatives of the Green kernel. On $\R^3$ they are bounded by $C|x-y|^{-4}$; on the fixed torus they are smooth away from the pole. Multiplication by $\chi$ gives a bound in $L^2_x$ by $C_\chi\norm b_2\norm z_2$. Thus $\chi\nabla p_z\in L^2_{r,x}$, and also $\chi b\cdot\nabla z\in L^2$. The heat equation for $\chi z$ has right-hand side consisting of these terms and $-\nu(2\nabla\chi\cdot\nabla z+(\Delta\chi)z)$, all in $L^2$. Hence the full-space Hilbert-triple chain rule gives a strong trace at zero. It is zero by weak continuity. This proves local vanishing of $\mu_z$. If the support shrinks to $K$, each point outside $K$ has such a bounded neighbourhood with $b=0$ near zero. The support statement follows. In particular it does not assert realization of an arbitrary measure on $K$.
\end{proof}

\subsection{The projection-valued localization}
\begin{theorem}\label{thm:pvm}
The measure $M_b$ of Theorem~\ref{thm:measure} is projection-valued, with countable additivity in the strong operator topology. In particular
\[
 M_b(B_1)M_b(B_2)=M_b(B_1\cap B_2),\qquad
 \mu_{M_b(B)z}=\mathbf1_B\mu_z.
\]
\end{theorem}
\begin{proof}
For real $\chi\in C_c^\infty(\R^3)$ (smooth periodic on the torus), put $q=(I-\Pp)(\chi z)=-\nabla(-\Delta)^{-1}(\nabla\chi\cdot z)$. The projection and Fourier bounds give $q\in L^\infty H^1$. Also $q(r)\to0$ strongly in $L^2$: on the whole space the Fourier transform of $\nabla\chi\cdot z(r)$ tends pointwise to zero by weak convergence, is bounded by $\|\nabla\chi\|_2 m(z)$, and the weight $|\xi|^{-2}$ is locally integrable in three dimensions. The high-frequency squared norm is bounded by $C K^{-2}m(z)^2$ outside frequency radius $K$. On the torus the same high-frequency bound and convergence of the finitely many low nonzero modes suffice; the zero mode of $q$ is zero.

Compute on positive times, using the full equation,
\begin{equation*}
\begin{aligned}
 \Lop_b(\Pp(\chi z))=\Pp\big[&p_z\nabla\chi+(b\cdot\nabla\chi)z\\
 &-\nu(2\nabla\chi\cdot\nabla z+z\Delta\chi)-(b\cdot\nabla)q\big]=:G.
\end{aligned}
\end{equation*}
Indeed $-\chi\nabla p_z=-\nabla(\chi p_z)+p_z\nabla\chi$; the derivatives commute with the projection, and replacing $\chi z$ by $\chi z-q$ subtracts the transport of $q$. By $b\in L^2L^6$, $z\in L^\infty L^2$ and the pressure multiplier bound, $p_z\in L^2L^{3/2}$. The first two terms localized by $\nabla\chi$ lie in $L^2L^{6/5}\subset L^2X^*$; the diffusion terms lie in $L^2L^2$. For the last term use divergence form and $q\in L^\infty L^6$, $b\in L^2L^3$, hence $q\otimes b\in L^2L^2$. Thus $G\in L^2X^*$. Testing from positive times and sending the lower endpoint to zero identifies the weak zero trace in this equation.

Subtract the strong-zero-trace solution of $\Lop_b k=G$ from Lemma~\ref{lem:strong}. This gives $T_\chi z=\Pp(\chi z)-k\in\N_b$ with $\|T_\chi z(r)-\chi z(r)\|_2\to0$. This property characterizes the element uniquely, since the norm of the difference tends to zero. Consequently $T_\chi$ is linear and
\[
 (T_\chi z,w)_{\N_b}=\int\chi\,d\mu_{z,w},\qquad
 m(T_\chi z)^2=\int\chi^2\,d\mu_z.
\]
In particular $T_{\chi_1}T_{\chi_2}=T_{\chi_1\chi_2}$ by the same asymptotic characterization.

For each $z$ and Borel $B$, approximate $\mathbf1_B$ by such smooth real functions in $L^2(\mu_z)$ using regularity of finite Radon measures. The images $T_\chi z$ converge in $\N_b$ by the norm identity. To identify the limit, use
\[
 \left|\int f\,d\mu_{z,w}\right|\le\|f\|_{L^2(\mu_z)}m(w).
\]
For simple functions this follows from Cauchy--Schwarz on the disjoint pieces and then for general functions by completion. Equivalently, the total variation on each piece is at most the geometric mean of the two positive measures there, by refining finite partitions. The limit is $M_b(B)z$ by the scalar pairing definition. Therefore $m(M_b(B)z)^2=\mu_z(B)=(M_b(B)z,z)_{\N_b}$. Self-adjointness and polarization imply idempotence. For disjoint sets the sum of their projections is a projection; taking the quadratic form on the range of either gives orthogonality. Decompose two arbitrary sets into disjoint pieces to obtain the intersection formula. Weak countable additivity upgrades to strong countable additivity since the projections of disjoint sets have orthogonal ranges and squared norms summing to at most $m(z)^2$. The measure identity for $M_b(B)z$ follows by applying the intersection formula to every Borel test set.
\end{proof}
\begin{corollary}\label{cor:localizedtrace}
For $Q_t(B)=J_tM_b(B)J_t^*$, $\tau_t(B)=\operatorname{Tr}Q_t(B)$ is a finite positive measure. The operator-valued measure is countably additive in trace norm, and
\[
 \lim_{t\downarrow0}\tau_t(B)=\dim(M_b(B)\N_b)
\]
with infinity allowed. Its rank is this dimension when finite and is infinite otherwise. If $\N_b$ is finite-dimensional, all $\mu_z$ are supported on one finite set of points of cardinality at most $\dim\N_b$.
\end{corollary}
\begin{proof}
Trace-class positivity follows from Theorems~\ref{thm:trace} and \ref{thm:pvm}. With an orthonormal basis of $M_b(B)\N_b$, the trace is the sum of $\|J_t e_j\|^2$. Countable additivity follows by summing over orthogonal ranges; for disjoint sets the trace norm of the positive tail equals its trace, tending to zero. The dimension limit follows by monotone convergence. For $K=J_t M_b(B)$, $\overline{\operatorname{Ran} KK^*}=\overline{\operatorname{Ran}K}$ by equality of the orthogonal complements. Injectivity of $J_t$ gives the rank assertion (an infinite-dimensional range cannot have finite-dimensional closure). In finite dimension, the commuting projections can be simultaneously diagonalized; each diagonal entry is a countably additive probability measure taking values only zero and one. Such a Radon measure is a point mass: two distinct support points would give disjoint open sets of positive mass, and regularity and second countability exclude mass outside the support. This gives the finite support assertion.
\end{proof}
The spatial projection $M_b(B)$ should not be confused with its compression $Q_t(B)$. Even for disjoint sets the latter need not commute on abstract operator grounds: in two dimensions take coordinate projections and an injective $J$ with $J^*J=\left(\begin{smallmatrix}1/2&1/4\\1/4&1/2\end{smallmatrix}\right)$. Their compressed rank-one ranges are neither equal nor orthogonal. This is an algebraic example, not a claim that a particular Oseen drift realizes these matrices. The ordinary spectral theorem for a separable representation of a projection-valued measure also allows a direct-integral description over a finite scalar control measure $\sum_j2^{-j}\mu_{e_j}$ (using a unit basis); no multiplicity-one assertion is made.

\section{Reflection and nonuniqueness with energy admissibility}\label{sec:example}
For the remainder of the construction-dependent sections assume the following input, stated explicitly so that the logical dependence on the companion work is visible.
\begin{hypothesis}\label{hyp:cascade}
On either domain there is a smooth-positive-time solenoidal drift $b\in C([0,T];H)\cap L^2(0,T;X)$, $b(0)=0$, with bounded spatial derivatives on closed positive intervals, and $t_n\downarrow0$, $\ell_n=2^{-n}$, $I_n=[t_{n+1},t_n]$, $|I_n|=\delta_n=\ell_n^2 n^{-2}$. On $I_n$ the drift vanishes near the endpoints, has spatial support in $B_{Cn^2\ell_n}$, and
\begin{equation}\label{eq:pulses}
 \sup_{I_n}\norm b_q\lesssim_q\ell_n^{3/q-1}n^{14},\quad
 \int_{I_n}\norm b_q^p\asymp_{p,q}\ell_n^{2+p(3/q-1)}n^{14p-2}\quad(p<\infty),
\end{equation}
with a corresponding two-sided supremum estimate for $p=\infty$. The bounds include $1\le p,q\le\infty$. There are a common reference path $v\in L^2(0,T;X)$, a function $f\in L^1(0,T;H)$ and smooth solenoidal unit profiles $V_n=v(t_n)$ at scale $\ell_n$ (compactly supported on $\R^3$), all chosen independently of viscosity. For every $\nu>0$ there is $z_\nu^0\in\N_b$, on the horizon $T$, with $m(z_\nu^0)=1$ satisfying, for $0<t\le T$,
\begin{equation}\label{eq:inputcomparison}
 \norm{z_\nu^0(t)-v(t)}_H\le M_\nu(t):=2\int_0^t\norm f_2+\left(\nu\int_0^t\norm{\nabla v}_2^2\right)^{1/2}.
\end{equation}
Only for Proposition~\ref{prop:force}, prescribe the complete control: on stage $n$ there are $\asymp n^{14}$ disjoint pulses with width $w_n\asymp\ell_n^2n^{-16}$ and amplitude $A_n\asymp\ell_n^{-1}n^{14}$, of the form
\[
 \pm A_n\eta((t-t_j)/w_n)B_j((x-x_j)/\ell_n).
\]
Here $\eta\in C_c^\infty(0,1)$ is fixed, nonnegative, nonconstant and of integral one; $B_j$ ranges over a fixed finite set of nonzero compactly supported solenoidal profiles. There is one translating control of the form $A_n\operatorname{curl}_y[\zeta(y-c)(c'\times(y-c))/2]$, where $y=x/\ell_n$, $ds/dt=A_n/\ell_n$, and $c(s)=d_n(1-\theta(s/d_n))e_1$, $0\le s\le d_n\asymp n^2$. The cutoff $\zeta$ is fixed, smooth and compactly supported, and $\theta$ is a fixed smooth step, flat near both ends. All remaining controls are zero. Local coordinates are used on the torus.
\end{hypothesis}
The explicit construction of the elementary stage, large-torus argument, cascade and homogeneous viscous launches (Sections 6--11) in the companion manuscript \cite{companion} give this input. The support bound here concerns the drift only: the two compact controls are separated by a distance comparable to $n^2$ before spatial scaling, and the compact translating control follows the line segment joining them. The homogeneous-launch estimate in the companion is \eqref{eq:inputcomparison}; it does not require the older forced corrector. In the companion notation the $4N_{0,n}$ pulses have width $h_n\delta_n/S_n$ and amplitude $\ell_n S_n/\delta_n$, where $S_n=4N_{0,n}h_n+1+d_n$ is the unnormalized duration. The only other nonzero control is the translating curl. These properties use the fixed implementation in its Sections 6--9 (in particular the displayed control-derivative and mixed-norm bounds), not just its existential Theorems 1--2. The node profiles and comparison follow from Sections 9--10; all controls and reference paths are fixed before viscosity is chosen. We do not reprove the companion's pressure-transfer construction in this paper.

\begin{theorem}[Reflection]\label{thm:reflection}
Under Hypothesis \ref{hyp:cascade}, for a fixed $\nu>0$ one may choose a node $R=t_k$ and a smooth solenoidal unit datum $g$ (compactly supported on $\R^3$) such that the following holds. Define
\[
 a(t)=\begin{cases}-b(R-t),&t<R,\\0,&t=R,\\b(t-R),&t>R.\end{cases}
\]
This single drift on $[0,2R]$ belongs to $C_tH\cap L^2_tX$ and to exactly the mixed spaces with $2/p+3/q>1$. There are distinct distributional solutions $u_\lambda$ for $-1\le\lambda\le1$, with datum $g$ attained strongly, with $D=D_b(g)>0$, such that for every $t\in[0,2R]$,
\begin{equation}\label{eq:reflection}
 \tfrac12\norm{u_\lambda(t)}_H^2+\nu\int_0^t\norm{\nabla u_\lambda}_2^2
 =\tfrac12\norm g_H^2-\frac D2
 \begin{cases}0,&t<R,\\1,&t=R,\\1-\lambda^2,&t>R.\end{cases}
\end{equation}
The energy inequality holds from $s=0$ and from every $s\ne R$ until every $t\ge s$. In this family it holds also from $s=R$ only for $\lambda=0$.
\end{theorem}
\begin{proof}
By injectivity, $z_\nu^0(R)\ne0$. Smooth solenoidal fields of the indicated kind are dense in $H$ (on $\R^3$ use frequency truncation away from zero and approximate the resulting vector potential by compactly supported smooth potentials before taking the curl). Choose a unit $g$ with $(g,z_\nu^0(R))\ne0$. By \eqref{eq:max}, $D\ge|(g,z_\nu^0(R))|^2>0$. Let $W=W_g$, $h=h_g$, $Z=Z_g$ and let $y$ solve $\Lop_b y=0$ with strong datum $h$ from Lemma \ref{lem:strong}. Set
\[
 u_\lambda(t)=\begin{cases}W(t),&0\le t<R,\\h,&t=R,\\y(t-R)+\lambda Z(t-R),&R<t\le2R.\end{cases}
\]
The weak traces at $R$ agree; integrating the weak equations up to the two sides gives cancelling initial terms, so there is no atom in the momentum equation. The energy class and weak continuity follow from the construction. Distinctness follows from $Z\ne0$. The reflected drift is continuous in $H$ because $b(0)=0$, and reflection preserves the mixed-norm memberships. At $R$ the left limiting squared norm is $\norm h^2+D$, and the right limiting squared norm is $\norm h^2+\lambda^2D$ by the weak zero trace and the strong trace of $y$. Energy identities on each open side yield \eqref{eq:reflection}. Subtracting the balance at $s$ from that at $t$ gives exactly the stated starting-time assertions. None of these solutions is strongly continuous from the left at $R$.
\end{proof}
\begin{corollary}\label{cor:small}
Given $0<\nu_0<\infty$, $\eps>0$ and a finite list of supercritical mixed spaces, the construction can be chosen with $D_b(g)\ge1-\eps$ for every $0<\nu\le\nu_0$, the same $a$ and $g$ for all these viscosities, and arbitrarily small drift norms in that list, $C_tH$ and $L^2_tX$.
\end{corollary}
\begin{proof}
Choose $R=t_k$, $g=V_k$. The bound \eqref{eq:inputcomparison} yields $(g,z_\nu^0(R))\ge1-M_{\nu_0}(R)$ uniformly in $\nu$. Choose $k$ so large that $M_{\nu_0}(t_k)<\min(1/2,\eps/2)$. Then \eqref{eq:max} gives $D_b(g)\ge (1-M_{\nu_0}(t_k))^2\ge1-\eps$. The norms of the restricted and reflected drift tend to zero by tail summability in the finite-exponent spaces and by the supremum bound in \eqref{eq:pulses} at the supercritical infinite-time endpoints $q<3$. The energy-class norms tend to zero by continuity at zero and absolute continuity of the time integral. The horizon and datum depend on $k$; extension by zero drift and the heat evolution after $2R$ can place the event in a fixed larger horizon. No fixed nonzero operator is claimed to attain defect one.
\end{proof}

\begin{corollary}[Simultaneous exit from the Prodi--Serrin classes]\label{cor:KW}
Assume Hypothesis~\ref{hyp:cascade} on $\T^3$. For each $\nu_0>0$ there exist $T>0$, a smooth solenoidal unit datum $g$ and a solenoidal drift $U\in C([0,T];H)\cap L^2(0,T;X)$, independent of $\nu$, with $U(0)=g$, $U(T)=0$. For every $0<\nu\le\nu_0$ there is an Oseen solution $u_\nu\in C_w([0,T];H)\cap L^2(0,T;X)$ with $u_\nu(0)=g$ strongly. Both fields are smooth on $[0,T)$ and, for every $1\le p,q\le\infty$ with $2/p+3/q\le1$, belong to $L^p(0,T';L^q)$ for each $T'<T$ but not to $L^p(0,T;L^q)$. Moreover,
\[
 \lim_{t\uparrow T}\norm{u_\nu(t)}_2^2-\norm{u_\nu(T)}_2^2>1/4.
\]
This gives an affirmative answer, under the construction hypothesis, to the final question in Kumar and Weber \cite[p.~23]{KW} for the diffusive passive-vector system in three dimensions.
\end{corollary}
\begin{proof}
Choose $R=t_k$, $g=V_k$ with $M_{\nu_0}(R)<1/4$, using \eqref{eq:inputcomparison}. The restricted defect $z_\nu^0$ has $m(z_\nu^0)=1$ and $\norm{z_\nu^0(R)-g}_2<1/4$. For $\delta>0$ put $T=R+\delta$ and choose $\eta\in C^\infty([0,1])$, $0\le\eta\le1$, equal to one near zero and zero near one. Define
\[
 U(t)=\begin{cases}\eta(t/\delta)g,&0\le t\le\delta,\\-b(T-t),&\delta\le t<T,\\0,&t=T.\end{cases}
\]
The two pieces agree on zero-control neighbourhoods of the join by the node hypothesis. Thus $U$ is smooth before $T$ and has the claimed energy regularity and traces. Solve the forward problem on the prefix with datum $g$. Smooth data and coefficients give smoothness up to the join. Subtracting $g$, the difference solves a zero-datum Oseen equation with force $\nu\Delta g-\eta(t/\delta)\Pp(g\cdot\nabla g)$. The norm estimate from the energy identity (or its regularized square root) gives, for $h_\nu=u_\nu(\delta)$,
\[
 \norm{h_\nu-g}_2\le\delta\bigl(\nu_0\norm{\Delta g}_2+\norm{\Pp(g\cdot\nabla g)}_2\bigr).
\]
Choose $\delta$ so that this is less than $1/4$, after fixing $k$. With $\norm{z_\nu^0(R)}_2\le1$, we obtain $(h_\nu,z_\nu^0(R))>1/2$. On the rest of the interval take the incoming solution $W_{h_\nu}(t-\delta)$ of Section~\ref{sec:representation}. Its weak terminal trace exists, the concatenation is smooth on compact preterminal intervals and solves the distributional equation by matching strong data at $\delta$. Its canonical pressure is recovered by the Riesz transforms as above. The representation \eqref{eq:max} gives $D_b(h_\nu)\ge |(h_\nu,z_\nu^0(R))|^2>1/4$.

The lower bounds in \eqref{eq:pulses} on every tail of the cascade show that $U$ fails every indicated mixed-norm condition on $(0,T)$. If $u_\nu\in L^p_tL^q_x$ for such a pair, $q\ge3$. With $\theta=3/q$, energy interpolation gives $U\in L^{2/\theta}_tL^{2/(1-2/q)}_x$, interpreted as $L^\infty_tL^2_x$ at $q=\infty$. Since $1/p+\theta/2\le1/2$, H\"older's inequality gives $u_\nu\otimes U\in L^2_tL^2_x$. The projected equation yields $\partial_tu_\nu\in L^2_tX^*$; the Hilbert-triple chain rule then gives strong continuity on $[0,T]$, contradicting the terminal defect. Smoothness on compact preterminal intervals gives all the asserted local memberships. Every choice except the solution is uniform for $0<\nu\le\nu_0$.
\end{proof}
Here the loss is at a weak terminal trace for fixed positive viscosity; it is not a vanishing-viscosity dissipation result. Neither a uniform spatial Sobolev budget as in the inviscid mixing problem nor a prescribed horizon is asserted, and $U$ is not required to solve the nonlinear Navier--Stokes equation.

\begin{theorem}[Local energy equality and inequality]\label{thm:localexample}
The solutions of Theorem \ref{thm:reflection}, with the canonical pressure $p_\lambda=\sum R_iR_j(a_ju_{\lambda,i})$ and $e_\lambda=|u_\lambda|^2/2$, satisfy on $(0,2R)\times\Omega$
\begin{equation}\label{eq:localexample}
 \partial_t e_\lambda-\nu\Delta e_\lambda+\nu|\nabla u_\lambda|^2
 +\operatorname{div}(ae_\lambda+p_\lambda u_\lambda)
 =-\tfrac12(1-\lambda^2)D\,\delta_{(R,0)}.
\end{equation}
In particular, $u_{-1}$ and $u_1$ are distinct solutions satisfying the distributional local energy equality and the global energy inequality from almost every starting time, including zero.
\end{theorem}
\begin{proof}
By the shrinking support and Theorem \ref{thm:measure}, $\mu_Z=D\delta_0$. The left and right limiting measures of $2e_\lambda$ at $R$ are $|h|^2dx+D\delta_0$ and $|h|^2dx+\lambda^2D\delta_0$, respectively. On each side the variational local equality \eqref{eq:local} holds. The pressure and flux have the integrability stated before Theorem \ref{thm:measure}; all volume terms in a strip shrinking to $R$ therefore vanish. Integration by parts with a smooth space-time test leaves the right trace minus the left trace, giving \eqref{eq:localexample}. Strong attainment at $0$ also permits the initial energy term in the integrated local formulation. Values at the single time $R$ are irrelevant to the distributional equality but not to the starting-time inequality in \eqref{eq:reflection}.
\end{proof}

\subsection{All continuations through the joining time}
\begin{proposition}\label{prop:allbranches}
For a prescribed reflected drift and incoming evolution $W_g$ under \eqref{hyp:b}, all energy-class weakly continuous continuations on the outgoing interval are $y+z$, $z\in\N_b$, where $y$ has strong datum $h_g$. With $Z=J_R^*g$ and $D=m(Z)^2$, global energy admissibility from zero (equivalently, from every starting time other than $R$) holds exactly when $m(z)^2\le D$. Admissibility from all starting times holds exactly for $z=0$. The local balance has right-hand side
\[
 \tfrac12\delta_R\otimes(\mu_z-\mu_Z).
\]
Thus local inequality is equivalent to $\mu_z\le\mu_Z$, and local equality to $\mu_z=\mu_Z$.
\end{proposition}
\begin{proof}
Positive-interval uniqueness fixes the incoming branch. Weak continuity fixes the joining value $h_g$; subtracting $y$ on the outgoing side gives precisely an element of $\N_b$. Conversely every such element glues distributionally by the matching weak traces. The norm limits on the two sides are $\|h_g\|^2+D$ and $\|h_g\|^2+m(z)^2$, respectively; the same subtraction of positive-time energy balances as in \eqref{eq:reflection}, now with $m(z)^2$ in place of $\lambda^2D$, gives all global statements. In particular, starting at $R$ requires $m(z)^2=0$. Theorem~\ref{thm:measure} gives the spatial traces $|h_g|^2dx+\mu_Z$ and $|h_g|^2dx+\mu_z$. Integrating the local equality on each side as in Theorem~\ref{thm:localexample} gives the stated jump; nonpositive distributions of this form are precisely nonpositive measures. This argument does not require the cascade or atomicity.
\end{proof}
For a localized single-center cascade all defect measures are $m(z)^2\delta_0$; in that case global and local admissibility agree. In general the local set is the closed convex set of $z$ satisfying $m(M_b(B)z)\le m(M_b(B)Z)$ for every Borel $B$, by Theorem~\ref{thm:pvm}; the global set is the closed ball of radius $\sqrt D$ in $\N_b$. The local set can be strictly smaller for an actual incoming datum. Take two unit defects $e_1,e_2$ at distinct sites furnished by Theorem~\ref{thm:multi}. By density of the range of $J_R^*$, choose $g$ with $m(J_R^*g-e_1)<1/4$. The defect $e_2/2$ satisfies the global criterion since $m(J_R^*g)>3/4$, but its mass at the second site is $1/4$, whereas the incoming defect has mass there less than $1/16$. The datum may also be chosen smooth by density. These statements classify continuations, not the subset selected by a given approximation scheme.

\section{Smooth approximation at fixed viscosity}\label{sec:approx}
Extend $b$ by zero outside $[0,R]$, and put $r_n=t_n$, $b_n=\mathbf1_{[r_n,R]}b$. The cut times lie in zero-control neighbourhoods. Define for $\sigma\ge0$
\begin{equation}\label{eq:An}
 A_{n,\sigma}(t)=-b_n(R-t)+b_n(t-R+2r_n-\sigma).
\end{equation}
The incoming drift ends at $s_n=R-r_n$; the outgoing drift begins at $s_n+\sigma$, in coordinate $r=r_n$. The drift is smooth and solenoidal, with disjoint incoming and outgoing supports in time. Extend the homogeneous evolutions by heat after the original end of the outgoing interval when necessary; when discussing convergence we may also restrict them to $[0,2R]$.
\begin{theorem}[Two selected branches and a continuum]\label{thm:approx}
For a fixed $\nu$ and the example above, smooth drifts of the form \eqref{eq:An} converge to $a$ in $C_tH\cap L^2_tX$ and in each supercritical $L^p_tL^q_x$ whenever $\sigma_n\to0$. Their solutions from the common smooth datum $g$ converge to $u_1$ for $\sigma_n=0$, and to $u_0$ for a suitable $\sigma_n\downarrow0$. Both convergences hold in $C_{\mathrm{loc}}([0,2R]\setminus\{R\};H)$ and in every $L^d_tH$, $1\le d<\infty$.

Moreover there is an injective curve $[0,1]\ni c\mapsto z_c\in\N_b$, selected by intermediate waits along a single common subsequence, with
\[
 z_0=0,\quad z_1=Z,\quad m(z_c-z_{c'})\le\sqrt{D|c-c'|},
 \qquad (z_c,Z)_{\N_b}=cD.
\]
In particular $c^2D\le m(z_c)^2\le cD$. No vanishing nonnegative thermal waits in this protocol can select $-Z$. Each limit equals $W$ before $R$ and $y+z$ after $R$ with $z\in\N_b$, $m(z)^2\le D$; hence it satisfies the global energy inequality from zero and every $s\ne R$ and the local energy inequality. This continuum assertion does not identify the limit with $u_\lambda$ for a specified intermediate $\lambda$.
\end{theorem}
\begin{proof}
The cutoff errors tend to zero by the tail bounds in \eqref{eq:pulses}, and the translation errors by continuity of translations in the corresponding Bochner spaces. For $p=\infty$ the supercritical pairs have $q<3$, and the supremum bound tends to zero at zero, so the zero extension is continuous in $L^q$. For $q=\infty$ and $p<\infty$, strong measurability follows from continuity on countably many positive stages (including the zero gaps); translation continuity is the usual Bochner $L^p$ statement. Thus the convergence holds for all the indicated spaces for the same sequence of waits.

The solution is $W$ up to $s_n$, with value $V(r_n)=k(r_n)+Z(r_n)$, where $k$ is the auxiliary solution in Theorem \ref{thm:representation}. With no wait, this value differs from $y(r_n)+Z(r_n)$ by $k(r_n)-y(r_n)\to0$ strongly. Forward contractivity and the shift of time imply convergence on every positive outgoing compact interval. The fixed positive-time terminal value is included by heat extension. For fixed $\sigma>0$, applying $H_\sigma$ to \eqref{eq:mild} gives
\[
 \|H_\sigma Z(r_n)\|_2\le C_{\nu,\sigma}m(Z)\int_0^{r_n}\|b(s)\|_2\,ds\longrightarrow0,
\]
since all kernel lags are at least $\sigma$. A diagonal choice $\bar\sigma_n\downarrow0$ therefore makes $H_{\bar\sigma_n}Z(r_n)\to0$ in $H$. Strong continuity of the heat semigroup and $k(r_n)\to h$ yield $H_{\bar\sigma_n}V(r_n)-y(r_n)\to0$. Contraction then gives the $u_0$ limit. For any waits $\sigma_n\ge\bar\sigma_n$ tending to zero, $\|H_{\sigma_n}Z(r_n)\|\le\|H_{\bar\sigma_n}Z(r_n)\|\to0$, so the same limit holds on such subsequences. On the incoming side convergence is exact on compact subsets; uniform energy bounds and dominated convergence give the $L^d_tH$ conclusions.

For completeness, we prove the continuum assertion without assuming a one-dimensional defect space. For any waits $0\le\sigma_n\le\bar\sigma_n$ the outgoing evolutions in the coordinate $r$ start from $x_n=H_{\sigma_n}V(r_n)$ at $r_n$. They are uniformly bounded in $L^\infty H\cap L^2X$. The data satisfy $x_n\rightharpoonup h$ by the weak trace and strong convergence of $H_{\sigma_n}$ on fixed tests. At each fixed $\tau>0$, $H_{\tau-r_n}x_n\to H_\tau h$ strongly: the $k(r_n)$ part tends strongly to $h$, and the $Z(r_n)$ part is killed by the heat at a time bounded below, by the preceding estimate. The Duhamel integrals for the outgoing evolutions on $[r_n,\tau]$ form a totally bounded subset of $H$ by exactly the early-kernel truncation and late-interval estimate in the compactness proof of Theorem \ref{thm:compact}. That argument used only a uniform $H$ bound on the solution, not its trace. Hence their values at $\tau$ are relatively compact. Extract a diagonal subsequence at a sequence of positive times tending to zero. Contractivity gives convergence in $C([\tau,R];H)$ for every $\tau>0$ and the energy identity for differences gives convergence in $L^2(\tau,R;X)$. Heat extension and uniform convergence away from zero allow the small time shifts in \eqref{eq:An}. Global energy bounds pass to the limit by lower semicontinuity. For the weak trace, smooth test pairings vary between $r_n$ and $r$ by at most
\[
 C_\phi\left(\sqrt r\,\norm{\nabla U_n}_{L^2_tL^2_x}+\int_0^r\norm b_2\right),
\]
where $U_n$ is the outgoing evolution and the uniform $H$ bound is absorbed in $C_\phi$. This tends to zero uniformly; the limit has trace $h$ by density. Its difference from $y$ is therefore some $z\in\N_b$. Since $\limsup\norm{x_n}^2\le\norm h^2+D$, local strong convergence and the energy bound give $m(z)^2\le D$ by letting the outgoing time tend to zero. The same proof as for \eqref{eq:reflection} and \eqref{eq:localexample} yields their analogues with $\lambda^2D$ replaced by $m(z)^2$. In particular the limits are admissible in the asserted senses.

To obtain a common parametrized family, let $a_n=Z(r_n)$ (here $a_n$ denotes a state, not the drift). For $c\in[0,1]$ choose $0\le\sigma_n(c)\le\bar\sigma_n$ such that
\[
 (H_{\sigma_n(c)}a_n,a_n)=(1-c)(H_{\bar\sigma_n}a_n,a_n)+c\|a_n\|^2.
\]
The heat multiplier makes this a continuous strictly decreasing function of the wait for $a_n\ne0$: on the torus the constant component is zero by conservation of mean and weak zero trace, and on the whole space there is no nonzero constant $L^2$ field. The endpoints are the two waits already constructed. For $c\ge c'$, the Fourier multiplier $B_n=H_{\sigma_n(c)}-H_{\sigma_n(c')}$ satisfies $0\le B_n\le I$; thus $\|B_na_n\|^2\le(B_na_n,a_n)\le D|c-c'|$, by $\|a_n\|^2\le D$. The regular component $H_{\sigma_n(c)}k(r_n)$ tends to $h$ uniformly in $c$ by strong continuity of the heat and $k(r_n)\to h$. Forward contraction bounds differences of outgoing evolutions by $\sqrt{D|c-c'|}+o(1)$ in the common outgoing clock, with the error uniform in both parameters.

Use the preceding compactness argument for rational parameters and the endpoints, with a diagonal subsequence. Finite rational nets and the uniform difference bound give uniform convergence in $c$ on each compact interval of positive outgoing times. The limiting family is jointly continuous there (uniform limits of continuous functions, or the difference bound and individual time continuity), so the small shifts of the physical clocks are also absorbed uniformly. Each limit is $y+z_c$ by the weak trace argument. Letting the outgoing time decrease to zero in the difference bound gives $m(z_c-z_{c'})\le\sqrt{D|c-c'|}$. In the outgoing clock at $R$, duality gives
\[
 (E(R,r_n)H_{\sigma_n(c)}V(r_n),g)=(H_{\sigma_n(c)}V(r_n),V(r_n)),
 \qquad (y(R),g)=\|h\|^2.
\]
In the last identity use the constant pairing of $V$ and $y$ and the strong trace of $y$. In the first expand $V(r_n)=k(r_n)+a_n$: the regular term tends to $\|h\|^2$, and the cross terms tend to zero uniformly in $c$ by self-adjointness of the heat, strong convergence of the regular part and weak convergence of $a_n$. The remaining term tends to $cD$ by its defining equation. Consequently $(z_c,Z)_{\N_b}=cD$ by Theorem~\ref{thm:representation}. Cauchy--Schwarz gives the lower norm bound and the difference estimate from $z_0=0$ gives the upper bound. The curve is injective and its squared norm takes every value in $[0,D]$ by continuity, without an assertion of monotonicity. For any nonnegative waits tending to zero, the same duality computation (in the outgoing clock, extending from a fixed positive time to $R$ by contraction when necessary) gives a nonnegative pairing with $Z$ for any limit, since $(H_\sigma a_n,a_n)\ge0$. This excludes $-Z$ for this protocol only. If $\dim\N_b=1$, the pairing implies $z_c=cZ$; no such dimension claim is established for the original cascade.

\end{proof}
\begin{figure}[htbp]
\centering
\begin{tikzpicture}[font=\normalfont\normalsize,>=Stealth]
\draw[->] (0,0)--(10.7,0) node[right] {$t$};
\draw[thick] (0,.8)--(4.3,.8) node[midway,above] {Incoming evolution};
\draw[dashed,thick] (4.3,.8)--(6.7,.8) node[midway,above] {Heat wait $\sigma$};
\draw[thick] (6.7,.8)--(10.2,.8) node[midway,above] {Outgoing evolution};
\foreach \x/\lab in {4.3/{s_n},6.7/{s_n+\sigma}}{\draw (\x,.1)--(\x,-.1) node[below] {$\lab$};\draw[densely dotted] (\x,.1)--(\x,.8);}
\node[align=center] at (5.5,-1.15) {The two joins approach $R$; the diagram is not to scale.};
\end{tikzpicture}
\caption{Truncation and heat waiting at fixed viscosity. A common subsequence of regularizations yields a continuous curve of outgoing limits.}
\end{figure}
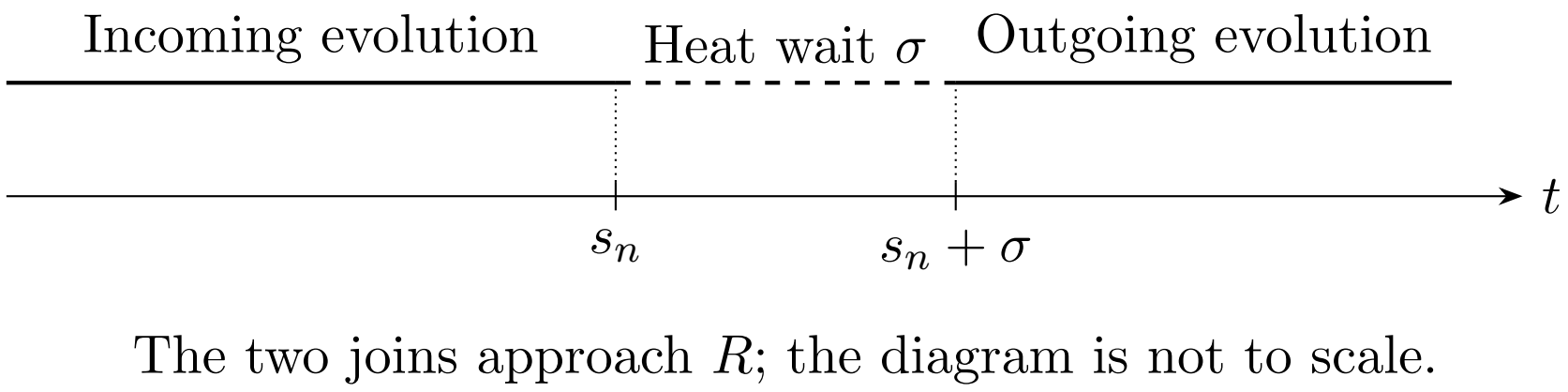
\begin{corollary}
The smooth-drift solution map for this datum and viscosity admits no continuous extension at $a$ in the indicated joint input topology with values in $L^1_tH$, or even in distributions.
\end{corollary}
\begin{proof}The two explicitly selected limits differ by $Z$ after $R$. This is a nonzero distribution and has strictly positive $L^1_tH$ norm because $m(Z)>0$.\end{proof}

\begin{corollary}[Dissipation measure of the approximation defect]\label{cor:viscmeasure}
Let $u_n$ be any of the convergent sequences in Theorem \ref{thm:approx}, with limit $u=W$ before $R$ and $y+z$ after $R$, and write $d_z=m(z)^2\le D$. Then the finite viscous dissipation measures on $(0,2R)\times\Omega$ satisfy
\[
 \nu |\nabla u_n|^2\,dt\,dx \ \rightharpoonup\ 
 \nu |\nabla u|^2\,dt\,dx+\frac{D-d_z}{2}\,\delta_{(R,0)}.
\]
There is convergence against bounded continuous tests as well as compactly supported tests. In particular the no-wait sequence converges strongly in $L^2_tX$, whereas for the dissipative branch $u_0$ the additional mass is $D/2$.
\end{corollary}
\begin{proof}
The approximations have uniform energy bounds, hence uniform $L^{10/3}_{t,x}$ bounds. Strong convergence in $L^2_{t,x}$, already obtained, implies strong convergence in $L^3_{t,x}$ by interpolation. The approximating drifts converge strongly in $L^3_tL^3_x$ by the supercritical membership, and the canonical pressures converge in $L^{3/2}_{t,x}$ by the Riesz estimates on the products. Consequently the energy densities converge in $L^1$, and the energy fluxes converge in $L^1$ as well, including on $\R^3$. Subtract the distributional local balance of the limit from the classical local balances of the approximations. The distributional limit of their nonnegative dissipation densities is exactly the measure displayed, using the analogue of \eqref{eq:localexample} for $z$.

For total masses, the classical identity and strong convergence at $2R$ give $\lim\nu\int|\nabla u_n|^2=(\norm g^2-\norm{u(2R)}^2)/2$. The limiting balance \eqref{eq:reflection}, with $\lambda^2 D$ replaced by $d_z$, identifies this with the total mass of the displayed measure. Vague convergence of finite positive measures together with convergence of their total masses gives tightness on the open space-time cylinder and hence convergence against bounded continuous functions. In particular no mass escapes to infinity or to the temporal endpoints. The gradients converge weakly in $L^2_{t,x}$ by the uniform bounds and strong convergence of the fields. If $d_z=D$, their norms also converge, yielding strong gradient convergence and then strong $L^2_tX$ convergence. The no-wait branch has this property, while the zero branch has $d_z=0$.
\end{proof}

\section{Concentration channels and realization of measures}\label{sec:multichannel}
\begin{theorem}\label{thm:multi}
Assume Hypothesis~\ref{hyp:cascade}. Given a nonempty finite or countably infinite family $(x_j)$ of pairwise distinct centers, each isolated in the set of centers, there is another drift satisfying \eqref{hyp:b}, continuous in $H$ up to zero and smooth at positive times, with the same exact mixed-norm membership region, for which there are orthonormal elements $Z_j\in\N_b$ with $\mu_{Z_j}=\delta_{x_j}$. The drift can be chosen independently of viscosity, and the assertion holds for each $\nu>0$. In the countably infinite case its defect space is infinite-dimensional. For $c=(c_j)\in\ell^2$ the defect $\sum_jc_jZ_j$ realizes the measure $\sum_j|c_j|^2\delta_{x_j}$.
\end{theorem}
\begin{proof}
Choose pairwise disjoint balls $B(x_j,\rho_j)$ with $\rho_j$ less than a third of the distance from $x_j$ to the other centers and less than the chart radius on the torus. For a singleton choose any sufficiently small radius; no uniform separation is needed. Use a translated copy $b_j$ of the original drift restricted to a node time $t_{k_j}<R$ and extended by zero thereafter. Choose strictly increasing $k_j\ge j$ large enough that the support is always inside $B(x_j,\rho_j/4)$ and $\|b_j\|_{C_tH}+\|b_j\|_{L^2_tX}\le2^{-j}$. These choices follow from the support and tail bounds and do not involve viscosity. The series $b=\sum b_j$ converges in both energy norms and is locally a finite sum in positive time, with smooth joins. On stage $I_n$ at most $n$ copies are present. The upper mixed-norm estimates in \eqref{eq:pulses} therefore acquire at most a factor $n$ in the spatial norm, harmless in each strictly supercritical space by exponential decay. For $p=\infty$, $q<3$ use the same polynomial factor in the supremum. The lower bounds of any one copy remain by separation of supports, giving failure in every critical and subcritical pair. No assertion is made about a uniform norm over exponent pairs.

For fixed viscosity let $v_j$ be the original zero-weak-trace solution for $b_j$, translated and extended by heat from the cutoff node. Its defect norm is one and its measure is $\delta_{x_j}$ by Theorem~\ref{thm:measure}. The cross terms with other drifts need not vanish. Choose a smooth $\psi_j$ zero on $B(x_j,\rho_j/2)$ and one outside $B(x_j,3\rho_j/4)$. On the support of $\psi_j$ the transport by $b_j$ vanishes. The full heat equation of $\psi_j v_j$ has forcing given by the diffusion commutators and $-\psi_j\nabla p_j$. The commutators are in $L^2L^2$; the separated kernel bound gives $\|\psi_j\nabla p_j\|_2\le C_j\|b_j\|_2\|v_j\|_2$, since the third derivative of the Newtonian kernel is in $L^2$ away from the pole, or by smoothness away from the pole on the torus. Thus this is a heat equation with $L^2L^2$ source and weak zero trace. The chain rule in the full Hilbert triple gives strong zero trace; the zero-data heat regularity used in the injectivity proof yields $\psi_j v_j\in L^\infty H^1$. On all other drift supports $\psi_j=1$. Hence $(\psi_j v_j)\otimes(b-b_j)$, belongs to $L^2L^2$ by $b-b_j\in L^2L^3$ and $\psi_j v_j\in L^\infty L^6$.

Solve $\Lop_b K_j=\B(b-b_j,v_j)$ with strong datum zero by Lemma~\ref{lem:strong}; the right-hand side lies in $L^2X^*$ by the tensor estimate. Then $Z_j=v_j-K_j\in\N_b$ and its measure is unchanged by the strong-zero correction. No uniformity of the constants $C_j$ is required, since each column is corrected separately. The measures of two different columns are mutually singular, so their polarized measure vanishes by Cauchy--Schwarz on Borel sets. The columns are orthonormal. Hilbert completeness and continuity of the polarized forms prove the assertion for every $\ell^2$ sequence.
\end{proof}

\subsection{Repeated limiting sites for the explicit stage construction}\label{sec:repeated}
The next result uses more than the abstract list in Hypothesis~\ref{hyp:cascade}: it uses the reference stage dynamics of the companion, including the projected transport loops, forced interpolation and exact compact translation. In particular the far-field estimate below is derived from these dynamics, not from support of the drift alone.
\begin{theorem}[Multiplicity at one site and repeated sites]\label{thm:repeat}
Assume the explicit construction of \cite[Sections 4--10]{companion}. Let $(x_j)$ be a nonempty finite or countable list whose distinct locations are isolated in the set of distinct locations; repetitions are allowed. There exists a new common drift $\widetilde b$, chosen independently of viscosity, with the energy and exact mixed-norm properties in Theorem~\ref{thm:multi}. For each $\nu>0$ it has an orthonormal family $Z_j\in\N_{\widetilde b}$ with
\[
 \mu_{\sum_j c_j Z_j}=\sum_j|c_j|^2\delta_{x_j},\qquad c\in\ell^2.
\]
In particular one can arrange $\dim\N_{\widetilde b}=\infty$ and $M_{\widetilde b}(\{x_0\})=I$ for a single prescribed location $x_0$.
\end{theorem}
\begin{proof}
Use the same stage lengths $\ell_n=2^{-n}$, $\delta_n=\ell_n^2 n^{-2}$ as in the companion and put $r_n^*=\ell_n n^7$. At each distinct location $x$ choose a small ball of radius $\rho_x$ such that these balls are disjoint (one ball per distinct location, and coordinate balls on the torus). Choose strictly increasing cutoff indices $k_j\ge j$ such that $t_{k_j}<R$ and for every $n\ge k_j$, $100n r_n^*<\rho_{x_j}$. Increase the first cutoff so that $r_{n+1}^*/r_n^*\in[1/2,3/4]$ and $Cn^2\ell_n\le r_n^*/100$ for all active stages, with $C$ covering all fixed support sizes. These choices exist by exponential decay. Copy $j$ is active on stages $n\ge k_j$. Its node center is $P_{j,n}=x_j+jr_n^*e_1$, using flat coordinates; at most $n$ copies are active on stage $n$.

In the first half of $I_n$ run the entire companion stage, spatially scaled by $\ell_n$ and centered at $P_{j,n+1}$, with time compressed to $\delta_n/2$. This transfers the compact profile of scale $\ell_n/2$ at that center to the profile of scale $\ell_n$ there, including its interpolation residual. In the second half translate the latter compact profile exactly to $P_{j,n}$, with center $x_j+j[(1-\theta)r_{n+1}^*+\theta r_n^*]e_1$, where $\theta$ is the same smooth step of the normalized half-stage time for all copies, flat near both ends. The drift for this part is $\operatorname{curl}_x[\zeta((x-c)/\ell_n)(c'\times(x-c))/2]$, with physical center $c$ and velocity $c'$; it equals $c'$ on the profile and hence gives exact projected transport there. Its speed is $O(jr_n^*/\delta_n)\le C\ell_n^{-1}n^{10}$, smaller than the first-half bound $C\ell_n^{-1}n^{14}$. Spatial derivatives of order one cost one additional factor $\ell_n^{-1}$. These controls have instantaneous support volume $O(\ell_n^3)$. Both controls vanish near the joins, and the reference profiles match exactly at the nodes.

The separation of centers at the same site during the first half is at least $r_n^*/2$ and remains so during the simultaneous translations of the second half. Distinct sites have distance at least $\rho_x+\rho_{x'}$, reduced by at most $\rho_x/100+\rho_{x'}/100$ by the shifts. The same inequalities hold using the flat torus distance; within each coordinate ball the displacements are small. The stage support radii are at most $Cn^2\ell_n$ in the first half, and $C\ell_n$ in the second. Thus the active controls are disjoint and every other first-half control is at distance at least $c r_n^*$ from the center of copy $j$. Sum the controls, extended by zero after their cutoff nodes, to define $\widetilde b$. This is a finite smooth sum on closed positive intervals. The single-copy estimates in the companion acquire at most a factor $n$ in each spatial norm. In particular $\sup_{I_n}\|\widetilde b\|_2\lesssim\ell_n^{1/2}n^{15}\to0$, and the squared energy costs are summable with the extra factor $n^2$. The upper mixed-norm estimates give every strictly supercritical pair, including $p=\infty,q<3$, by exponential decay. One fixed copy supplies the lower bounds in all sufficiently late stages of the cascade (those with large $n$): spatial disjointness and the first-half fixed pulse fraction preserve the lower bounds in \eqref{eq:pulses}. Thus the exact mixed-norm region is unchanged. All choices of the controls precede $\nu$.

We next bound interactions on the reference path of copy $j$. In the first half let $U_n(s,y)$, $a_n(s,y)$ be the unit-stage reference and drift of the companion, in coordinates centered at $P_{j,n+1}$. There $\|U_n\|_2\le1$, $\sup_s\|a_n\|_2\lesssim n^{12}$ and the drift is supported in a ball of radius $Cn^2$. On the whole space, $|\nabla^4 G(y)|\lesssim |y|^{-5}$ for the Newtonian kernel; on the unit-stage torus of period $L_n=2\pi/\ell_n$,
\[
 |\nabla^4 G_{L_n}(y)|\le C\operatorname{dist}_{L_n}(y,0)^{-5}
\]
by scaling the unit torus Green kernel, using its Newtonian singularity and smooth remainder off the pole. Thus the constant is independent of $n$. Outside the controls and for distance at least $c n^7$ from the stage center, the gradient of $U_n$ vanishes initially. During the loops the advective part is zero there, and differentiation of the pressure gradient bounds the time derivative of $\nabla_y U_n$ by $C n^{-35}\|a_n\otimes U_n\|_1\le C n^{-23}$. Integrate over the unit clock. During interpolation the far gradient is a scalar multiple of its value at the end of the loops, and during the final translation it vanishes there because the profile is compact. This proves $\sup_s|\nabla_y U_n(s,y)|\le C n^{-23}$ at these distances. In particular no compactness of the intermediate loop state has been assumed.

Write $v_j$ for the physical reference path. On the other controls its first-half gradient is bounded by $C\ell_n^{-5/2}n^{-23}$. Each other drift has $L^2$ norm at most $C\ell_n^{1/2}n^{14}$. Applying $\Pp$ only after estimating the product, we obtain
\[
 \int_{I_n}\left\|\Pp\big[(\widetilde b-b_j)\cdot\nabla v_j\big]\right\|_2
 \le C\delta_n n\ell_n^{1/2}n^{14}\ell_n^{-5/2}n^{-23}
 = Cn^{-10}.
\]
The interaction is identically zero in the second half, by disjoint compact translations. Therefore the reference equation with drift $\widetilde b$ has residual $F_j=f_j+\Pp[(\widetilde b-b_j)\cdot\nabla v_j]$ of finite $L^1_tH$ norm up to $t_{k_j}$, since the original residual costs $Cn^{-2}$ per stage. The gradient cost of $v_j$ is at most $Cn^{-2}$ per stage by the original bounds in the first half and the fixed-scale compact profile in the second. Also $\sup\|v_j\|\le1$ and its norm tends to one by the interpolation estimate. Each reference has zero weak trace: its unit node profiles have shrinking support and converge weakly to zero; between nodes, pairing against a smooth solenoidal test has integrable derivative by the residual and the bound $\|\widetilde b\|_2\|v_j\|_2\|\nabla\phi\|_\infty$. Density gives the assertion for all tests in $H$.

For fixed $j,\nu$ launch homogeneous solutions for the total drift from the exact node profiles at $t_m$, $m>k_j$. On positive intervals the residual is smooth in time and space in the required energy norms, so the comparison with $v_j$ is justified by the variational chain rule. If $e$ is the difference from $v_j$, its squared norm obeys
\[
 \frac{d}{dt}\|e\|_2^2+\nu\|\nabla e\|_2^2\le2\|F_j\|_2\|e\|_2+\nu\|\nabla v_j\|_2^2.
\]
With zero initial difference this bounds $\|e(t)\|_2$ by $2\int_0^t\|F_j\|_2+(\nu\int_0^t\|\nabla v_j\|_2^2)^{1/2}=o(1)$ as $t\downarrow0$. At an intermediate node this controls the difference of two launches; contraction and the energy identity for their difference give Cauchy convergence in $C_tH\cap L^2_tX$ on every closed positive interval up to $t_{k_j}$. The launches have uniform global energy bounds by their unit data. The limit therefore lies in the global energy class, has weak zero trace by the reference comparison, and has entrance norm one. The equation passes to the limit on positive intervals and at zero by integrability of the tested terms and the weak trace. Continue the solution after $t_{k_j}$ by the positive-time evolution for the full drift, not by free heat unless that drift is zero. This defines $Z_j$ on the common horizon. The canonical pressure belongs to $L^{5/3}_{t,x}$ by energy interpolation and the Riesz bounds.

At common sufficiently small nodes, different reference profiles are compactly supported on disjoint balls, even if the limiting locations coincide. The comparison tends to zero for each fixed copy. Therefore the pairings of $Z_i,Z_j$ tend to $\delta_{ij}$ along the nodes, and the same holds for the full limit by polarization of \eqref{eq:m}. By Theorem~\ref{thm:measure}, the squared-density measures have full limits, hence their node limits identify $\mu_{Z_j}=\delta_{x_j}$. Similarly the cross measures vanish, since the node products of the references vanish identically and the errors go to zero in $L^1$ for the products. Finite sums and then completeness and total variation continuity give the asserted formula for every $\ell^2$ sequence.

Finally set all $x_j=x_0$ and use infinitely many copies. The whole drift, not merely each copy, is supported at stage $n$ in a ball of radius $C(nr_n^*+n^2\ell_n)\to0$ about $x_0$. The localization and no-loss-at-infinity conclusions of Theorem~\ref{thm:measure} apply to every element of $\N_{\widetilde b}$, showing its measure is supported at $x_0$. Thus $M_{\widetilde b}(\{x_0\})=I$, and the countably infinite orthonormal family gives infinite dimension.
\end{proof}
The result makes no assertion about the dimension of the original single cascade. The columns constructed here need not span the new defect space. For multiple locations, other defects may occur at accumulation sites. No estimate on the external force for this modified moving-center protocol is inferred from the single-cascade force estimate.

\subsection{Realization by incoming data and its cost}\label{sec:cost}
Fix the drift, viscosity and horizon, and write $J=J_R$, $A=J^*$, $M=M_b$, and $\tau=\tau_R$. In this subsection no cascade hypothesis is needed. For finite nonnegative measures define
\[
 \mathcal C(\mu)=\inf_{\mu_{Ag}=\mu}\|g\|_H^2,\qquad
 \mathcal C_\epsilon(\mu)=\inf_{\|\mu_{Ag}-\mu\|_{\rm TV}\le\epsilon}\|g\|_H^2,
\]
with the infimum of an empty set equal to infinity.
\begin{proposition}[Realization and cost]\label{prop:cost}
The incoming measures are dense in the set of defect measures for total variation, also when the incoming data are restricted to smooth solenoidal fields (compactly supported in the whole space). For each $L\ge0$, the set of measures realized by data with $\|g\|_H^2\le L$ is compact in total variation. Both infima above are attained whenever finite; $\mathcal C$ is lower semicontinuous in total variation and $\mathcal C_\epsilon(\mu)\uparrow\mathcal C(\mu)$ as $\epsilon\downarrow0$. Moreover,
\begin{equation}\label{eq:costbound}
 \mu_{Ag}(B)\le \|g\|_H^2\|Q_R(B)\|\le \|g\|_H^2\tau(B)
\end{equation}
for every Borel set $B$.
If infinitely many pairwise disjoint Borel sets have nonzero $M(B)$, some unit defect measures cannot be realized by any incoming datum. Every sequence approximating such a measure in total variation has data norms tending to infinity.
\end{proposition}
\begin{proof}
For a finite Borel partition $(B_i)$, orthogonality and Cauchy--Schwarz give
\[
 \sum_i|\mu_z(B_i)-\mu_w(B_i)|
 \le\sum_i m(M(B_i)(z-w))m(M(B_i)(z+w))
 \le m(z-w)m(z+w).
\]
Taking the supremum gives the total variation bound. The range of $A$ is dense by injectivity of $J$, and smooth data are dense in $H$. If $g_n$ lies in a fixed closed ball, extract a weakly convergent subsequence $g_n\rightharpoonup g$ in that ball. Compactness of $A$ gives $Ag_n\to Ag$ in defect norm and thus total variation convergence of the measures. This proves compactness. The same argument for a bounded minimizing sequence proves attainment, including for the closed approximate constraint. It identifies the finite sublevel sets of $\mathcal C$ with the compact images of the balls and proves lower semicontinuity. Since $\mathcal C_\epsilon\le\mathcal C$ and increases as $\epsilon$ decreases, if its limit is finite the bounded approximate minimizers have a weak limit realizing $\mu$, with norm squared at most that limit. This proves the claimed limit also in the extended sense. Scaling $g$ shows $\mathcal C(a\mu)=a\mathcal C(\mu)$ for $a>0$, and $\mathcal C(0)=0$.

The first identity underlying \eqref{eq:costbound} is $\mu_{Ag}(B)=(Q_R(B)g,g)$. The norm of a positive trace-class operator is at most its trace. If $(B_j)$ are disjoint with nonzero projections, injectivity of $J$ gives $\tau(B_j)>0$, and finiteness of $\tau(\Omega)$ allows a subsequence $(B_{j_k})$ with $\tau(B_{j_k})\le2^{-3k}$. Choose unit $w_k\in M(B_{j_k})\N_b$ and set $z=\sum_{k\ge1}2^{-k/2}w_k$. It has norm one and $\mu_z(B_{j_k})=2^{-k}$. Equality with an incoming measure would require $\|g\|^2\ge2^{2k}$ for every $k$, which is impossible. A bounded subsequence of approximating data would give an exact realization by compactness, so every approximating sequence has diverging norms.
\end{proof}
\begin{proposition}[Spectral cost formula]\label{prop:singcost}
Let $(e_j)$ be an orthonormal eigenbasis of $J^*J$ in $\N_b$, with positive eigenvalues $\lambda_j$. The range of $A$ is the set of $z$ with
\[
 E(z):=\sum_j\frac{|(z,e_j)_{\N_b}|^2}{\lambda_j}<\infty.
\]
The least squared norm of an incoming datum realizing this vector is $E(z)$. Consequently
\begin{equation}\label{eq:spectralcost}
 \mathcal C(\mu)=\inf_{\mu_z=\mu} E(z),
\end{equation}
with attainment when finite. If $\N_b$ is finite-dimensional, all its defect measures are realizable. If $\N_b\ne\{0\}$ and $M(\{x\})=I_{\N_b}$, every mass $\alpha\delta_x$, $\alpha\ge0$, is realizable and its cost is $\alpha/\|Q_R\|$.
\end{proposition}
\begin{proof}
Injectivity and compactness of $J$ give the stated basis (the zero-dimensional case is vacuous). The vectors $f_j=Je_j/\sqrt{\lambda_j}$ form an orthonormal basis of $\overline{\operatorname{Ran}J}=(\ker A)^\perp$. The $e_j$ coefficient of $Ag$ equals $\sqrt{\lambda_j}(g,f_j)_H$. Thus a preimage exists precisely when the displayed sum is finite, and the least norm preimage is $\sum_j (z,e_j)_{\N_b}f_j/\sqrt{\lambda_j}$; adding a vector of $\ker A$ increases its squared norm. Minimizing over measures gives \eqref{eq:spectralcost} and attainment follows from Proposition~\ref{prop:cost}. Finite dimension makes the sum finite for all vectors. In the single-site case $\mu_{Ag}=\|Ag\|_{\N_b}^2\delta_x$, hence $\alpha\le\|Q_R\|\|g\|^2$. A top unit eigenvector of the nonzero positive compact operator $Q_R$, scaled by $\sqrt{\alpha/\|Q_R\|}$, attains the bound.
\end{proof}
In general \eqref{eq:costbound} is only necessary, not a spectral characterization of the range. For example, on an abstract $\ell^2$ space take $J$ diagonal with entries $\sqrt{\lambda_j}$, where $\lambda_j=2^{-j}$ for $j\ge1$, and take the coordinate spectral measure. The target masses $\mu(\{j\})=\lambda_j$ satisfy $\mu(B)=\tau(B)\le2\|Q_R(B)\|$ for every Borel set $B$ (by the geometric series), but every vector with those masses has $E(z)=\infty$. This is an operator-theoretic example, not a claim that an Oseen drift has exactly this diagonal structure. Infinite dimension at a single site is therefore a different realization problem from infinitely many spatial sites. The spectral formula does not require the spatial projections to commute with $J^*J$.

\section{A forced Navier--Stokes realization}\label{sec:force}
\begin{proposition}\label{prop:force}
Under the fixed-pulse part of Hypothesis \ref{hyp:cascade}, the reflected drift $a$ is an energy-class solution in $C([0,2R];H)$ of forced Navier--Stokes, with solenoidal force
\[
 F_\nu=\partial_t a-\nu\Delta a+\Pp\operatorname{div}(a\otimes a).
\]
It has datum zero, equality of energy, $F_\nu\in L^2_tH^{-1}$, and, among $1\le d\le\infty$,
\begin{equation}\label{eq:force}
 F_\nu\in L^d_tH\quad\Longleftrightarrow\quad d<4/3.
\end{equation}
The forces defined from the smooth approximations in Theorem \ref{thm:approx} converge to $F_\nu$ in $L^2_tH^{-1}$ and every $L^d_tH$ with $1\le d<4/3$.
\end{proposition}
\begin{proof}
The pulse width is $\asymp\ell_n^2n^{-16}$ and amplitude $\asymp\ell_n^{-1}n^{14}$; each spatial support has volume $O(\ell_n^3)$. For the translating control choose the smooth center path $c(s)=d_n(1-\theta(s/d_n))e_1$ in unnormalized time, with a fixed smooth cutoff $\theta$ rising from zero to one and $d_n\asymp n^2$. Its velocity and acceleration are bounded there, so the same upper bounds hold after normalization. On each physical stage,
\begin{align*}
 \norm{\partial_t b}_\infty&\lesssim\ell_n^{-3}n^{30},&
 \norm{\Delta b}_\infty&\lesssim\ell_n^{-3}n^{14},&
 \norm{(b\cdot\nabla)b}_\infty&\lesssim\ell_n^{-3}n^{28}.
\end{align*}
The last term is projected only after estimating its unprojected norm. The Sobolev dual embedding $L^{6/5}\hookrightarrow H^{-1}$ and projection bounds yield, for $d<\infty$, stage costs at most
\[
 C_{\nu,d}\ell_n^{2-3d/2}n^{30d-2}\quad\text{in }L^d_tH\text{ to power }d,
 \qquad C_\nu\ell_n n^{58}\quad\text{in }L^2_tH^{-1}\text{ squared}.
\]
The costs are summable for $d<4/3$ and in the stated dual space. The same estimates separately show $\partial_t a\in L^2_tH^{-1}$; no time atom occurs at the join because $a$ is strongly continuous there. The chain rule and $a\otimes a\in L^2_{t,x}$ (by the $L^4_tL^4_x$ membership) give the energy equality with work of $F_\nu$.

For the converse in \eqref{eq:force}, a fixed nonconstant pulse shape has derivative bounded below in absolute value on a subinterval of positive relative length. On the union of such subintervals, of total measure comparable to $\delta_n$, $\norm{\partial_t b}_2\gtrsim\ell_n^{-3/2}n^{30}$. The profiles are nonzero and fixed before dilation. This derivative is already solenoidal; projection cannot diminish it. The $L^2$ norms of the other two terms are at most $C_\nu\ell_n^{-3/2}n^{14}$ and $C\ell_n^{-3/2}n^{28}$. Their sum is asymptotically smaller for each fixed $\nu$, so the reverse triangle inequality gives the lower bound $c\ell_n^{-3/2}n^{30}$ for the force. At $d=4/3$ the stage costs from below are $c n^{38}$; for larger finite $d$ the exponential factor diverges, and the essential supremum is unbounded. Reflection does not change this dominance. In fact the weak endpoint also fails: if $L_n=c\ell_n^{-3/2}n^{30}$ is the lower bound on a set of times of measure $\gtrsim\delta_n$, then $L_n\delta_n^{3/4}\gtrsim n^{57/2}\to\infty$. This is sharpness for the chosen implementation, not for all possible drifts exhibiting nonuniqueness.

For the approximations, the pieces in \eqref{eq:An} are disjoint in time, so the quadratic term has no cross term between pieces. Cutoff times lie in zero neighbourhoods, hence time derivatives of cut pieces have no atom. Writing $N=\Pp\operatorname{div}(b\otimes b)$, the forces on the incoming and outgoing pieces are respectively $b'+\nu\Delta b+N$ and $b'-\nu\Delta b+N$, restricted to $[r_n,R]$ in the corresponding clocks of \eqref{eq:An}. All three terms have the integrabilities just proved; tails tend to zero and Bochner translations are continuous for the finite time exponents. Restricting to the common horizon preserves convergence.
\end{proof}
The force depends on the prescribed drift and on $\nu$. The smooth approximations have different forces that converge; this is not a construction of two Navier--Stokes velocities for identical data and force.

\section{Possible energy jumps of Navier--Stokes}\label{sec:NS}
Let $U$ be an unforced Leray--Hopf solution on either domain, with a weakly continuous representative, and assume $U$ is bounded in space-time on each compact subinterval of $[t_0,t_*)$. Assume strong attainment at the regular starting time $t_0$. For $R=t_*-t_0$, let $b(r)=-U(t_*-r)$ and $g=U(t_0)$. Then \eqref{hyp:b} holds, and $W_g(t)=U(t_0+t)$ for $0\le t<R$ by positive-interval Oseen uniqueness. Thus Theorems \ref{thm:representation} and \ref{thm:measure} yield
\begin{equation}\label{eq:NS}
 \lim_{t\uparrow t_*}\norm{U(t)}_2^2-\norm{U(t_*)}_2^2
 =(Q_bU(t_0),U(t_0))_H,
\end{equation}
with the analogous localized measure representation. In regions where $U$ remains locally bounded the defect measure vanishes by Theorem \ref{thm:measure}. The scalar total defect in \eqref{eq:NS} is zero if and only if $U(t_0)$ is orthogonal to $\operatorname{Ran}J_R$. This is weaker than demanding that $\N_b$ vanish. The reversed drift additionally satisfies
\[
 \partial_r b+\nu\Delta b+\B(b,b)=0,\qquad b(R)=-U(t_0).
\]
If the terminal measure has an atom of mass $\alpha>0$ at $x$, then $\mu_Z(\{x\})=\alpha$ since $|h_g|^2dx$ has no atoms. Theorem~\ref{thm:pvm} gives $w=M_b(\{x\})Z/\sqrt\alpha$ with $m(w)=1$, $\mu_w=\delta_x$ and $(g,J_Rw)=\sqrt\alpha$. Moreover the limiting measure of $|V(r)-\sqrt\alpha\,w(r)|^2\,dx$ has no residual atom at $x$, since $Z-\sqrt\alpha\,w$ has none there and $k$ has strong trace. In the periodic Navier--Stokes setting this recovers the normalized adjoint, concentration and constant pairing of Huang's Theorem~2.3(b) \cite{HHA}; it does not recover the catalogue of orthogonal Hodge packets or the uniform full-tail saturation and delayed second-order obstructions proved there. Huang's relative pressure-work principle \cite[Theorems B and B$'$]{HHB} applies to a prescribed smooth-preterminal periodic solenoidal drift with integrable spatial supremum norm. The incoming periodic example of Section~\ref{sec:example} satisfies these assumptions by \eqref{eq:pulses}. Its terminal atom has squared-norm mass $D>0$; for each fixed regular restart the accumulated relative pressure work has terminal limsup at least $D/2$. The mesoscopic localization requires the ordered choice of radius, restart and observation time in Theorem B$'$. These conclusions are not claimed as new consequences of the abstract operator alone. These comparisons do not prove existence of an atom for an unforced Navier--Stokes solution.

This constraint is absent from the construction in Section \ref{sec:example}. The conserved pairing $(b(r),z(r))$ for $z\in\N_b$ is not necessarily zero merely because $z(r)\rightharpoonup0$: for the reversed weakly continuous Navier--Stokes trajectory considered here $b$ has a weak trace at zero, which alone does not determine the limit of a weak--weak pairing. The general drift assumption \eqref{hyp:b} need not even provide a weak trace for $b$. Proving orthogonality using the nonlinear constraint is an open problem here, not a consequence of \eqref{eq:NS}. If $U\in L^4_tL^4_x$, then $U\otimes U\in L^2_{t,x}$ and $\partial_t U\in L^2X^*$; the chain rule gives strong continuity and energy equality, hence zero defect. The same integrability of an Oseen drift alone does not give the requisite product integrability for the transported solution.

The full linearization around a trajectory $a$ contains $\B(w,a)$ in addition to $\B(a,w)$. The extra quadratic pairing does not generally cancel. A bound by $\norm{\nabla a}_\infty\norm w_2^2$ has a nonintegrable coefficient for the cascade (the active pulses give costs bounded below by $c n^{12}$). No compensating structure is established here. Neither \eqref{eq:NS} nor the forced realization yields nonlinear nonuniqueness. Excluding jumps at the ends of regular intervals would also leave the question of defects spread over singular time sets and would not by itself prove global regularity.

\section{Further questions}
The dimension of the defect space for the original single cascade is unknown. The spectral theorem gives a maximizer for fixed $b$, but the spectrum depends on the drift and viscosity. Our intermediate-wait argument gives a H\"older curve, not necessarily every scalar multiple of $Z$. The separated and repeated-site constructions realize countably many channels for new drifts, not an upper bound or a multiplicity statement for the original one. Propositions~\ref{prop:cost} and \ref{prop:singcost} give an obstruction and a variational characterization of incoming measures; a more explicit characterization for concrete drifts and the realization of diffuse measures remain open. Nonuniqueness with strong continuity at all times, or with an energy inequality imposed from every starting time, is not proved by reflection: at $s=R$ the weak representative has lost the concentrated norm. These questions, together with the nonlinear orthogonality problem, remain separate research directions.

\section*{Use of generative AI}
During the preparation of this manuscript, the authors used ChatGPT (OpenAI) as an AI-assisted tool. The authors have critically reviewed, verified, and edited all AI-assisted content and take full responsibility for the accuracy, originality, scientific integrity, and final content of the published work.

\end{document}